\documentclass[11pt,letterpaper]{article}
\usepackage[T1]{fontenc}
\usepackage{lmodern}
\usepackage[margin=1in]{geometry}
\usepackage{mathtools,amssymb,amsthm,bm}
\usepackage{graphicx,booktabs,enumitem}
\usepackage[section]{algorithm}
\usepackage[font=small,labelfont=bf]{caption}
\usepackage[section]{placeins}
\usepackage{microtype}
\usepackage[hidelinks]{hyperref}
\hypersetup{
  pdftitle={Halpern Averaging and Adaptive Restart in Proximal Augmented Lagrangian Methods},
  pdfkeywords={Halpern iteration, proximal augmented Lagrangian method, adaptive restart, inverse problems}
}
\allowdisplaybreaks[1]
\numberwithin{equation}{section}
\counterwithin{figure}{section}
\counterwithin{table}{section}
\newtheorem{theorem}{Theorem}[section]
\newtheorem{lemma}[theorem]{Lemma}
\newtheorem{proposition}[theorem]{Proposition}
\newtheorem{corollary}[theorem]{Corollary}
\theoremstyle{definition}
\newtheorem{assumption}[theorem]{Assumption}
\newtheorem{remark}[theorem]{Remark}
\newcommand{\email}[1]{\href{mailto:#1}{\texttt{#1}}}

\newlist{algsteps}{enumerate}{1}
\setlist[algsteps]{label=\arabic*.,leftmargin=*,itemsep=2pt,topsep=4pt,parsep=0pt}
\newenvironment{paperalgorithm}[1]{%
  \begin{algorithm}[!htbp]\caption{#1}\small
}{\end{algorithm}}

\title{\bfseries Halpern Averaging and Adaptive Restart\\
in Proximal Augmented Lagrangian Methods}
\author{Ning Zhang\thanks{School of Computer Science and Technology, Dongguan University of Technology, Dongguan 523808, China
(\email{zhangning@dgut.edu.cn}).}
\and Liwei Zhang\thanks{National Frontiers Science Center for Industrial Intelligence and Systems Optimization, Northeastern University, Shenyang
110819, China (\email{zhanglw@mail.neu.edu.cn}).}}
\date{}

\newcommand{\R}{\mathbb R}
\newcommand{\dist}{\operatorname{dist}}
\newcommand{\prox}{\operatorname{prox}}
\newcommand{\Fix}{\operatorname{Fix}}

\newcommand{\cA}{\mathcal A}
\newcommand{\cM}{\mathcal M}
\newcommand{\cR}{\mathcal R}
\newcommand{\eps}{\varepsilon}

\begin{document}
\maketitle
\begin{abstract}
This paper studies Halpern acceleration of an inexact proximal
augmented Lagrangian method for convex nonlinear programming.
A computable bound on the Karush-Kuhn-Tucker residual guides
adaptive restart. With or without restart, $O(\eps^{-1})$
subproblem solves suffice for accuracy $\eps$ without
a local error bound. With other inputs fixed, adaptive restart
requires $o(\eps^{-1})$ solves as $\eps\downarrow0$.
Quadratic experiments illustrate why averaging helps when
curvature is low and directions with small singular values
dominate the initial residual.
For linear inverse problems with compact injective
operators and exact data, suppose the initial residual energy
at small singular values follows a power law with exponent $q>2$.
Adaptive restart reduces the fixed-anchor cost from
$\Theta(\eps^{-1})$ to $\Theta(\eps^{-2/q})$ exact solves without
knowing $q$. It requires logarithmically many solves for
nonzero finite singular expansions.Numerical experiments examine the predicted rates and compare the proposed method with existing accelerated methods
\end{abstract}
\par

\section{Introduction}\label{sec:intro}
Consider the convex nonlinear program
\begin{equation}\label{prob}
 \min_{x\in\R^n} F(x)=f(x)+p(x)
 \quad\text{subject to}\quad g(x)\le0,\qquad X=\operatorname{dom}p .
\end{equation}
Here $g=(g_1,\ldots,g_m)^{\mathsf T}$ and the inequalities hold
componentwise. In \eqref{prob}, $f,g_i:\R^n\to\R$ are convex
and continuously differentiable, and $p$ is proper, closed,
and convex with a computable proximal map. We assume that the
Lagrangian of \eqref{prob} has a saddle point. Each iteration
of the proximal augmented Lagrangian method (ALM) involves a
strongly convex subproblem that is usually solved inexactly.
The cost of reaching a prescribed accuracy depends on the number
of subproblems and the work needed to solve each one. This paper
examines when Halpern averaging reduces that cost and how long
to average before restarting.

Convergence rates for accelerated ALMs often describe the
decay of objective error and constraint violation
\cite{BotCsetnekNguyen2023,HeHuFang2025}. For linear equalities,
Xu \cite[Theorem~2.9]{Xu2017} bounds both quantities by
$O(k^{-2})$ at a weighted primal average after $k$ exact
subproblem solves. For convex inequalities, Zhang et al.\
\cite[Theorem~4.2]{ZhangZhuangZhang2026} accelerate the multiplier
update and increase the penalty linearly. With prescribed inner
accuracies, their bounds at a weighted average are
$O((1+\log k)/k^2)$. Using Nesterov
acceleration, He \cite{He2026Nesterov} obtains $O(k^{-2})$ bounds
at the last iterate under a weighted summability condition on
primal stationarity errors. To assess both the primal variable
and the multiplier, we seek a pair whose Karush-Kuhn-Tucker
(KKT) residual is at most $\eps$. This criterion measures
feasibility, stationarity, and complementarity at the same pair
\cite{LuMei2023,LuZhou2023}.

The exact proximal ALM update is a nonexpansive map whose fixed
points are the KKT pairs \cite{Rockafellar1976}. The step length
in Section~\ref{sec:model} measures the fixed point residual at
the center and bounds the KKT residual at the new pair.
This motivates applying Halpern averaging \cite{Halpern1967}
to both variables, with weight $1/(k+2)$ on the initial pair,
called the anchor. With exact solves and a fixed
anchor, the iterates converge \cite{Wittmann1992} and the fixed
point residual has a sharp $O(1/k)$ bound \cite{Lieder2021,ParkRyu2022}.
Fast Krasnosel'ski\u{\i}-Mann (KM) iteration \cite{BotNguyen2023KM}
and a second-order Halpern method \cite{ZhangZhouZhang2026SAHM}
achieve $o(1/k)$. For the preconditioned alternating direction
method of multipliers (ADMM), Sun et al.\ \cite{SunYuanZhangZhao2025}
obtain $O(1/k)$ with Halpern averaging and $o(1/k)$ with fast
KM for the proximal KKT residual and absolute objective gap at
an intermediate iterate.

The gain from anchoring depends on how the error evolves during
ordinary iteration. For an affine map, the exact Halpern iterate
is the arithmetic mean of the ordinary iterates from the anchor
\cite[Proposition~3.4]{ChenRelations}. Errors that rotate before
they shrink can cancel in this mean, as planar examples suggest
\cite{BravoCominettiLee2026,ParkRyu2022}. In the quadratic
programs of Theorem~\ref{thm:direction}, errors associated with
small singular values rotate slowly. At low curvature, their
amplitudes can decay even more slowly. Averaging then saves
steps if these components alone keep the residual above its
target. The same directions
that affect regularization rates in linear inverse problems
\cite{HohageWeidling2017,Kindermann2021} can thus determine how
long to average. Restarting from a recent average, as studied
for bilinear problems \cite{ApplegateHinderLuLubin2023,LiEtAl2022Restart},
limits the influence of large initial errors. Different components
can govern successive residual reductions, so a period long enough
for cancellation at one stage may be too short at the next.

Existing strategies include periodic restarts
\cite{SunYuanZhangZhao2025} and joint updates of the period and
penalty \cite{ChenHPRLP,ChenHPRQP}. Our rule keeps the penalty
fixed and builds on the residual tests of Lu and Yang
\cite{LuYang2024} and Liu et al.\ \cite{LiuCaoYinWen2026}.
Such tests can yield linear convergence under a local error
bound \cite{LuYang2024,LuPengYang2026}, which controls distance
to the solution set by a multiple of the residual.
For conic programs, Lin et al.\ \cite[Theorem~1(a)]{LinXiongGeYe2026}
bound the KKT residual by $O(1/k)$ across restarts without this
assumption, using one additional primal-dual step. With inexact
solves, the exact fixed point residual is generally unknown.
Xu \cite[(1.9)]{Xu2021}
measures inner accuracy by the subproblem objective gap.
Yang et al.~\cite[(3.1a)]{YangEtAl2026} bound the distance to
the exact resolvent step. For a fixed anchor, their results
\cite[Theorem~4.2 and Corollary~4.4]{YangEtAl2026} give a
computable residual estimate if the weighted tolerances
$(k+1)e_k$ are square summable for $0<\omega<2$ or summable
for $\omega=2$. Our fixed-anchor comparison uses summability
for all $0<\omega\le2$. For the proximal ALM, a computable
subgradient of the subproblem objective bounds both the objective
gap and the step error.

This paper develops an adaptive restart rule for the inexact
proximal ALM with Halpern averaging. The rule in Section~\ref{sec:model}
uses a computable KKT residual bound to decide when to stop,
restart, or extend the averaging period. In Section~\ref{sec:convergence},
we prove that $O(\eps^{-1})$ subproblem solves suffice with or
without restart, including all retries. When only $\eps$ varies,
adaptive restart requires $o(\eps^{-1})$ solves without a local
error bound. A fixed infinite-dimensional example in
Proposition~\ref{prop:restart-sharp} rules out any smaller power
of $\eps^{-1}$ in general.
Section~\ref{sec:why} relates the savings from averaging in
quadratic programs to curvature and the initial residual.
For a family of nonlinear inequalities, we show that averaging
also reduces the number of gradient evaluations.
Section~\ref{sec:periods} shows how the restart period adapts to
the data in linear inverse problems with a compact injective
operator. Under the power law \eqref{tail}, restart reduces the exact
solve count from $\Theta(\eps^{-1})$ with a fixed anchor to
$\Theta(\eps^{-2/q})$ without prior knowledge of $q>2$. The
same rule takes $\Theta(\log(1/\eps))$ solves for nonzero finite
singular expansions. No nondecreasing schedule chosen independently
of the data and tolerance attains both rates under the same
endpoint test. Section~\ref{sec:experiments} examines the predicted
rates numerically and compares the proposed method with other
accelerated algorithms.

\section{The Halpern proximal ALM with adaptive restart}\label{sec:model}
This section introduces the notation and derives a computable
bound for stopping and restarting. The Halpern update with a
fixed anchor defines one trial of the adaptive method.

Write $w=(x,y)$ for a primal-dual pair and $w_x=x$ for its
primal component. In \eqref{prob}, $Jg(x)$ is the Jacobian of
$g$ and $C=\R_+^m$ is the multiplier set. For $Ax=b$, take
$g(x)=Ax-b$ and let $C$ be the entire multiplier space.
The adjoint $A^*$ is the transpose in Euclidean spaces.
For a proper closed convex function $\psi$, the subdifferential
$\partial\psi(x)$ consists of the vectors $v$ such that
$\psi(u)\ge\psi(x)+\langle v,u-x\rangle$ for all $u$.
For $\lambda>0$, the proximal map $\prox_{\lambda\psi}(v)$
returns the unique minimizer of $\psi(u)+\|u-v\|^2/(2\lambda)$.
For the indicator function of $C$, the subdifferential is the
normal cone $N_C$ and the proximal map is the orthogonal
projection $P_C$.
A positive definite weight $M$ defines the inner product
$\langle u,v\rangle_M=\langle u,Mv\rangle$, the squared norm
$\|u\|_M^2=\langle u,u\rangle_M$, and the distance
$\dist_M(u,S)=\inf_{v\in S}\|u-v\|_M$.
For positive functions, $O$ and $\Omega$ denote upper and lower
bounds up to constant factors, respectively. Both $\Theta$ and
$\asymp$ denote two-sided bounds, and $a=o(b)$ means $a/b\to0$. We write $a_j\sim b_j$ if $a_j/b_j\to1$.

Let $\tau>0$ be the proximal parameter and $\beta>0$ the penalty
parameter. The KKT operator $\cA$ and the weight $\cM$ are
\begin{equation}\label{KKT-op}
 \cA(w)=\binom{\nabla f(x)+\partial p(x)+Jg(x)^*y}
                  {-g(x)+N_C(y)},\qquad
 \cM=\operatorname{diag}(\tau^{-1}I,\beta^{-1}I).
\end{equation}
The inclusion $0\in\cA(w)$ expresses stationarity in the first
block and, for \eqref{prob}, feasibility $g(x)\le0$, $y\ge0$
and complementarity $\langle y,g(x)\rangle=0$ in the second.
For equalities, $N_C(y)=\{0\}$ and the second block gives $Ax=b$.
Given $\eps>0$, we seek a pair $\widehat w=(\widehat x,\widehat y)$
and a residual vector $\widehat v$ satisfying
\begin{equation}\label{output-accuracy}
 \widehat v\in\cA(\widehat w),\qquad \|\widehat v\|_{\cM^{-1}}\le\eps.
\end{equation}
Here $\|\widehat v\|_{\cM^{-1}}^2=\tau\|\widehat v_x\|^2+
\beta\|\widehat v_y\|^2$. The target $\eps$ stays fixed, while
the inner tolerance $e\ge0$ may vary between solves.

\subsection{An inexactness criterion for the proximal subproblem}\label{sec:accuracy}
Given $w=(x,y)$, the proximal ALM minimizes
$\Phi(u;w)=p(u)+h(u;w)$, where
\begin{equation}\label{subproblem-generic}
 h(u; w)=f(u)+\frac{1}{2\beta}(\|P_C(y+\beta g(u))\|^2-\|y\|^2)
                  +\frac{1}{2\tau}\|u-x\|^2.
\end{equation}
The penalty is the maximum over $v\in C$ of
$\langle v,g(u)\rangle-\|v-y\|^2/(2\beta)$. It is convex in $u$
since inequality multipliers are nonnegative and equalities
are affine. The proximal term makes $\Phi$ strongly convex
with modulus $1/\tau$. Accelerated proximal gradient (APG)
\cite{BeckTeboulle2009} is one way to approximate its unique
minimizer.

The center $w$ determines the subproblem. Starting at
$\xi\in X=\operatorname{dom}p$, which may differ from $x$,
the inner solver $(\widehat w,r_x)=\operatorname{Solve}(w,e,\xi)$
returns $\widehat w=(\widehat x,\widehat y)$ and a subgradient satisfying
\begin{equation}\label{inner-accuracy}
 r_x\in\partial\Phi(\widehat x; w),\,\,\,
 \sqrt{\tau}\|r_x\|\le e,\,\,\,\hbox{and}\,\,\,
 \widehat y=P_C(y+\beta g(\widehat x)).
\end{equation}
Strong convexity and \eqref{inner-accuracy} give
$\Phi(\widehat x;w)-\min_u\Phi(u; w)
\le\tau\|r_x\|^2/2\le e^2/2$. For $e=0$, the returned pair
defines the exact proximal step $Tw$. Its fixed point residual is
\[
 \cR_T(w)=\|w-Tw\|_{\cM}.
\]
For any solve, define
\begin{equation}\label{restart-upper}
 \widehat v=\cM(w-\widehat w)+(r_x,0)\,\,\,\hbox{and}\,\,\,
 U(w,e)=\|w-\widehat w\|_{\cM}+e .
\end{equation}
The length of an inexact step can underestimate $\cR_T(w)$.
Adding $e$ gives an upper bound for restarting and ensures that
$U(w,e)\le\eps$ certifies \eqref{output-accuracy} at $\widehat w$.

\begin{proposition}\label{prop:computable}
The exact step $T=(I+\cM^{-1}\cA)^{-1}$ is the resolvent
of $\cM^{-1}\cA$. Its fixed points are precisely the
KKT pairs, and their primal components form the solution set of
\eqref{prob}. For $0<\omega\le2$, the maps $Q=(1-\omega)I+\omega T$
and $I-T$ are nonexpansive in the $\cM$-norm. Every solve satisfying
\eqref{inner-accuracy} gives $\widehat v\in\cA(\widehat w)$ and
\begin{equation}\label{restart-upper-properties}
\|\widehat w-Tw\|_{\cM}\le e \,\,\,\hbox{and}\,\,\,
 \max\{\|\widehat v\|_{\cM^{-1}},\cR_T(w)\}\le U(w,e)\le\cR_T(w)+2e.
\end{equation}
\end{proposition}
\begin{proof}
The KKT conditions are the saddle point conditions for
$F(x)+\langle y,g(x)\rangle$ on $X\times C$. Thus any KKT pair
gives a primal minimizer. Conversely, if $y^*$ is a saddle
point multiplier and $x$ is any minimizer, feasibility and
the saddle inequalities give $F(x)+\langle y^*,g(x)\rangle
=F(x)$. Hence $(x,y^*)$ is a saddle point. The projection in \eqref{inner-accuracy} gives
$(y-\widehat y)/\beta+g(\widehat x)\in N_C(\widehat y)$.
Since the penalty gradient is $Jg(\widehat x)^*\widehat y$,
the subgradient and multiplier conditions are equivalent to
$\cM(w-\widehat w)+(r_x,0)\in\cA(\widehat w)$. Setting $r_x=0$
gives the resolvent formula and the fixed point claim. In general,
$\widehat w=T(w+(\tau r_x,0))$.

Adding the saddle subgradient inequalities gives monotonicity
of $\cA$. Applying it to $\cM(u-Tu)\in\cA(Tu)$ and the
corresponding inclusion at $u'$ yields
$\|Tu-Tu'\|_{\cM}^2\le\langle Tu-Tu',u-u'\rangle_{\cM}$.
This is firm nonexpansiveness of $T$, so $2T-I$ is nonexpansive.
The maps $Q$ and $I-T$ are convex combinations of $I$ with
$2T-I$ and $I-2T$, respectively. Thus neither increases distances.
Finally, $\|\widehat w-Tw\|_{\cM}\le\sqrt\tau\|r_x\|\le e$
by nonexpansiveness of $T$. The triangle inequality in
\eqref{restart-upper} gives \eqref{restart-upper-properties}.
\end{proof}

\subsection{Halpern averaging and adaptive restart}\label{sec:restart-rule}
A trial starts at $w^0=a$. For $k\ge0$, let $\widehat w^k$ be
the pair returned by $\operatorname{Solve}(w^k,e_k,\xi)$.
With relaxation $0<\omega\le2$, the Halpern update for the
primal variable and the multiplier is
\begin{equation}\label{alg:base}
 w^{k+1}=\frac{1}{k+2}a+\frac{k+1}{k+2}
 \bigl[(1-\omega)w^k+\omega\widehat w^k\bigr].
\end{equation}
As the residual decreases, the old anchor can slow progress.
Restarting updates the anchor and resets $k$ to zero.
Lu and Yang \cite[(10)]{LuYang2024} and Liu et al.\
\cite[(32)]{LiuCaoYinWen2026} compare fixed point residuals at
the iterate and the anchor. With inexact solves these residuals
are generally unknown. Our restarted Halpern method (RH) in
Algorithm~\ref{alg:restart} tests $U$ in \eqref{restart-upper}
against geometric targets and keeps the penalty fixed.

An initial solve gives $U_0=U(a_0,e_0)$. At stage $s$, a trial
takes $\ell$ steps of \eqref{alg:base} from $z^0=a_s$ and tests
$U_{\rm end}$ at $z^\ell$. Unless RH stops, it accepts $z^\ell$
if $U_{\rm end}\le\rho U_s$ and otherwise retries from $a_s$
with twice the period. Here $U_s=\rho^sU_0$ and $0<\rho<1$.
Let $c_\omega=\max\{1,\omega\}$ and $H_\ell=\sum_{i=1}^\ell 1/i$.
The step and endpoint tolerances are
\begin{equation}\label{adaptive-budget}
 e_{s,j}=\frac{2\theta U_s}{c_\omega H_\ell}\,\frac{1}{j+1}
 \quad(0\le j<\ell),\qquad e_s^{\rm end}=\chi U_s .
\end{equation}
Every solve at stage $s$ starts at $\xi_s\in X$. When $\omega>1$,
$z_x^\ell$ may lie outside $X$, so the next stage starts its
inner solves at $\widehat z_x^\ell$.

Algorithm~\ref{alg:restart} reduces to the inexact
method without restart (Appendix~\ref{app:fixed-apg}) if a single trial uses
the tolerances $e_k$ from Section~\ref{sec:fixed} in place of
\eqref{adaptive-budget} and ends only when $U(w^k,e_k)\le\eps$.
The anchor $a=w^0=a_0\in X\times C$ remains fixed. For each
$k\ge0$, the stopping test and the update in \eqref{alg:base}
use the same inexact solve starting at $\xi=a_{0,x}$.

\begin{paperalgorithm}{Halpern inexact proximal ALM with adaptive restart\label{alg:restart}}
\textbf{Input} Anchor $a_0$ with $a_{0,x}\in X$,
initial period $\ell_{\rm init}\in\{1,2,\ldots\}$, parameters
$\tau,\beta>0$, $0<\omega\le2$, $0<\rho<1$,
and target accuracy $\eps>0$.
For inexact solves, choose $e_0,\theta,\chi>0$ with
$\theta+2\chi<\rho$. For exact solves, set $e_0=\theta=\chi=0$.
\begin{algsteps}
\item Set $s=0$, $\ell=\ell_{\rm init}$, and $\xi_0=a_{0,x}$.
\item Compute $(\widehat a_0,r_x)=\operatorname{Solve}(a_0,e_0,\xi_0)$
and $U_0=U(a_0,e_0)$. If $U_0\le\eps$, return $\widehat a_0$ and
its KKT residual vector from \eqref{restart-upper}.
\item \textbf{Repeat}
\item Set $z^0=a_s$ and compute the tolerances in \eqref{adaptive-budget} for this trial.
\item For $j=0,\ldots,\ell-1$, compute
$(\widehat z^j,r_x^j)=\operatorname{Solve}(z^j,e_{s,j},\xi_s)$
and set
\[
 z^{j+1}=\frac{1}{j+2}a_s+
 \frac{j+1}{j+2}\bigl[(1-\omega)z^j+\omega\widehat z^j\bigr].
\]
\item Compute $(\widehat z^\ell,r_x^\ell)=
\operatorname{Solve}(z^\ell,e_s^{\rm end},\xi_s)$ and
$U_{\rm end}=U(z^\ell,e_s^{\rm end})$.
\item If $U_{\rm end}\le\eps$, return $\widehat z^\ell$ and its
KKT residual vector from \eqref{restart-upper}.
\item If $U_{\rm end}>\rho U_s$, double $\ell$ and return to step 4.
\item Set $a_{s+1}=z^\ell$ and $U_{s+1}=\rho U_s$. Keep $\ell$ unchanged.
\item Set $\xi_{s+1}=z^\ell_x$ if $\omega\le1$ and
$\xi_{s+1}=\widehat z^\ell_x$ otherwise. Increase $s$ by one.
\item \textbf{End repeat}
\end{algsteps}
\end{paperalgorithm}

\section{Convergence and iteration complexity}\label{sec:convergence}
We bound the residual within a trial and then count all subproblem
solves $N_{\rm sub}(\eps)$, including initialization, retries,
and endpoint tests. These bounds apply to any solver satisfying
\eqref{inner-accuracy}. Only the APG evaluation counts require
the following assumption.

\begin{assumption}\label{ass:local-bounds}
At each given $w$, $\nabla h(\cdot\,; w)$ has a known Lipschitz
constant $L$ on a convex set containing the minimizer and all APG
iterates, extrapolated points, and test points for that solve.
The bound $\tau^{-1}\le L\le\bar L$ holds uniformly over all
solves and stopping tolerances.
\end{assumption}

Set $\kappa=\tau\bar L$. Each APG block starts with zero
momentum and takes $m_A=\lceil4\sqrt{\tau L}\rceil$ steps of
size $1/L$ \cite[Theorem~4.4]{BeckTeboulle2009}. At the last
iterate $u$, set $u^+=\prox_{p/L}(u-\nabla h(u;w)/L)$ and test
\eqref{inner-accuracy} with $r_x=L(u-u^+)+\nabla h(u^+;w)-\nabla h(u;w)$.
If the test fails, restart APG at $u$. Each block and test use
$m_A+2$ gradient and $m_A+1$ proximal evaluations. The cost
bound follows from the contraction per block (see Appendix~\ref{app:one-solve} for
details and Appendix~\ref{app:strong} for strongly convex objectives).

\begin{lemma}\label{lem:distance-apg}
Under Assumption~\ref{ass:local-bounds}, let
$u^*$ minimize $\Phi(\cdot\,; w)$ and set $d=\|\xi-u^*\|$.
At the test after block $b\ge1$, the computed subgradient satisfies
\begin{equation}\label{apg-test-bound}
 r_x\in\partial\Phi(u^+; w),\qquad
 \|r_x\|\le4L\|u-u^*\|\le4L\,2^{-b}d .
\end{equation}
For $e>0$, APG meets \eqref{inner-accuracy} in
\begin{equation}\label{distance-apg-count}
 O\!\left(\sqrt{\tau L}\left[1+\log^+\!\left(
 \frac{4\sqrt\tau Ld}{e}\right)\right]\right)
\end{equation}
gradient and proximal evaluations, where $\log^+t=\log\max\{1,t\}$.
\end{lemma}
\begin{proof}
For a block starting at $u_0$, strong convexity and the APG
bound \cite[Theorem~4.4]{BeckTeboulle2009} give
$\|u-u^*\|\le2\sqrt{\tau L}\|u_0-u^*\|/(m_A+1)\le\|u_0-u^*\|/2$.
Proximal optimality gives the inclusion in \eqref{apg-test-bound}.
Since $\|u^+-u^*\|\le\|u-u^*\|$ by the proximal gradient inequality,
$\|r_x\|\le2L\|u-u^+\|\le4L\,2^{-b}d$. Counting blocks until
$4\sqrt\tau L\,2^{-b}d\le e$ gives \eqref{distance-apg-count}.
\end{proof}

\subsection{Residual estimates for a single trial}\label{sec:fixed}
Consider $k$ steps of \eqref{alg:base} from $w^0=a$ with arbitrary
subproblem tolerances $e_j\ge0$ for $0\le j<k$. For a trial of
length $\ell$ at stage $s$ of Algorithm~\ref{alg:restart}, take
$a=a_s$, $w^j=z^j$, and $e_j=e_{s,j}$ for $0\le j<\ell$.
Only the endpoint test uses $e_s^{\rm end}$.

To isolate the effect of inexact solves, compare $w^k$ with
$b^k$ generated by $b^0=a$ and $(j+2)b^{j+1}=a+(j+1)Qb^j$.
Set $\Fix T=\{w:Tw=w\}=\Fix Q$ and $D_0=\dist_{\cM}(a,\Fix T)$.
Since $Q$ is nonexpansive by Proposition~\ref{prop:computable}
and $\|b^k-Qb^k\|_{\cM}=\omega\cR_T(b^k)$, Lieder's estimates
\cite[p.~408 and Theorem~2.1]{Lieder2021} give, for $w^*\in\Fix T$,
\begin{equation}\label{eq:exact-displacement}
 k\cR_T(b^k)\le\frac{2}{\omega}\|a-b^k\|_{\cM}\,\,\,\hbox{and}\,\,\,
 (k+1)\cR_T(b^k)\le\frac{2}{\omega}\|a-w^*\|_{\cM}.
\end{equation}

By Proposition~\ref{prop:computable},
$\|\widehat w^j-Tw^j\|_{\cM}\le e_j$. Subtracting the exact
update from \eqref{alg:base} and using nonexpansiveness of $Q$ yield
\[
 (j+2)\|w^{j+1}-b^{j+1}\|_{\cM}
 \le (j+1)\|w^j-b^j\|_{\cM}+\omega(j+1)e_j .
\]
Since $w^0=b^0$, summing over $j=0,\ldots,k-1$ and applying
nonexpansiveness of $I-T$ and \eqref{eq:exact-displacement} yield
\begin{equation}\label{weighted-global}
 \|w^k-b^k\|_{\cM}\le\frac{\omega E_k}{k+1},\qquad
 \cR_T(w^k)\le\frac{2D_0/\omega+\omega E_k}{k+1},
\end{equation}
where $E_k=\sum_{j=0}^{k-1}(j+1)e_j$ and $E_0=0$.

For the fixed anchor in Section~\ref{sec:restart-rule}, the weights
in $E_k$ allow larger errors early in the run. For $\eta>0$, set
$\delta_k=1/(1+\log(k+1))$ and
$e_k=\eta(\delta_k-\delta_{k+1})/[c_\omega(k+1)]$.
Then $c_\omega E_k=\eta(1-\delta_k)$ and
$2(\delta_k-\delta_{k+1})\le\delta_k$ since
$\delta_k/\delta_{k+1}\le1+\log 2<2$. Hence
\eqref{restart-upper-properties} and \eqref{weighted-global} give
\begin{equation}\label{base-computable-rate}
 U(w^k,e_k)\le\frac{2D_0/\omega+\omega E_k+2(k+1)e_k}{k+1}
 \le\frac{2D_0/\omega+\eta}{k+1}.
\end{equation}
Thus $\lceil(2D_0/\omega+\eta)/\eps\rceil$ solves suffice for
\eqref{output-accuracy}. Appendix~\ref{app:fixed-apg} gives the limit and APG cost.

\subsection{Convergence and cost with adaptive restart}\label{sec:restart}
This subsection analyzes the convergence and iteration complexity
of Algorithm~\ref{alg:restart} using the residual estimates for
a single trial in Section~\ref{sec:fixed}. The analysis extends
to real Hilbert spaces provided that $\Fix T\ne\varnothing$
and the properties in Proposition~\ref{prop:computable} hold.
In the proof below, norms and distances are taken with respect to $\cM$.

At stage $s$, Algorithm~\ref{alg:restart} may need several trials
to reach the target $\rho U_s$. Theorem~\ref{thm:adaptive-total}
gives iteration complexity bounds that account for all trials
and establishes weak convergence of the iterates when the
stopping test is omitted.

\begin{theorem}\label{thm:adaptive-total}
Suppose $U_0>0$ and each solve in Algorithm~\ref{alg:restart}
meets its tolerance. Each stage takes finitely many trials.
For $0<\eps<U_0$, the worst-case count is
$N_{\rm sub}(\eps)=O(\eps^{-1})$, including all failed trials.
Let $U_m=\rho^mU_0$. If the data, parameters, and inner solver
choices are fixed and only the stopping tolerance varies, then
\begin{equation}\label{restart-little-o}
 \sum_{m=1}^\infty [U_m N_{\rm sub}(U_m)]^2<\infty,\qquad
 N_{\rm sub}(\eps)=o(\eps^{-1})\quad\text{as }\eps\downarrow0 .
\end{equation}
Without the stopping test, the anchors, trial iterates, and outputs
converge weakly to the same fixed point. In finite dimensions,
all three sequences converge in norm to this fixed point.
\end{theorem}
\begin{proof}
First omit the stopping test and retain the restart rule.
The initial solve gives $\cR_T(a_0)\le U_0$, and each restart gives
$\cR_T(a_{s+1})\le U_{\rm end}\le\rho U_s=U_{s+1}$.
Let $D_s=\dist(a_s,\Fix T)$ and let $b^j$ denote the exact
iterates of Section~\ref{sec:fixed} with $a=a_s$. All trials
at stage $s$ share this exact sequence. For a trial of length
$\ell$, \eqref{weighted-global} and \eqref{adaptive-budget} yield
\[
\|z^j-b^j\|\le\frac{2\omega\theta U_s}{c_\omega H_\ell}
 \frac{j}{j+1}\le\theta U_s,\quad 0\le j\le\ell,
\]
since $H_\ell\ge2\ell/(\ell+1)$. Using $e_s^{\rm end}=\chi U_s$,
nonexpansiveness of $I-T$, and \eqref{eq:exact-displacement} gives
\begin{equation}\label{acceptance-estimate}
 U_{\rm end}\le\cR_T(b^\ell)+(\theta+2\chi)U_s
 \le\frac{2D_s}{\omega(\ell+1)}+(\theta+2\chi)U_s .
\end{equation}
Set $c=\rho-\theta-2\chi>0$. Any trial of length
$\ell\ge2D_s/(\omega cU_s)$ meets the target. Doubling the
period after each failure therefore gives an accepted length
$\ell_s$ after finitely many trials.
For $p\in\Fix T$, the nonexpansiveness of $Q$ gives
$\|b^j-p\|\le\|a_s-p\|$ by induction. Since
$\|a_{s+1}-b^{\ell_s}\|\le\theta U_s$, the sequence
$\|a_s-p\|+\theta U_s/(1-\rho)$ is nonincreasing.
Thus $D=\sup_sD_s\le D_0+\theta U_0/(1-\rho)$.
Each $\ell_s$ is either
$\ell_{\rm init}$ or twice a length rejected at some stage $i\le s$.
Since $U_i\ge U_s$, this gives
$\ell_s\le\max\{\ell_{\rm init},4D/(\omega cU_s)\}$.

Let $S=\min\{m:U_m\le\eps\}$. With the stopping test in place,
the method terminates by the end of stage $S-1$. Since each
failure doubles the period, the trial lengths at stage $s$
sum to less than $2\ell_s$. A trial costs $\ell+1\le2\ell$
solves, including the endpoint check. Adding the initial
solve gives
\begin{equation}\label{adaptive-subproblems}
 N_{\rm sub}(\eps)\le1+4\sum_{s=0}^{S-1}\ell_s=O(\eps^{-1}),
\end{equation}
since $\sum_{s<S}U_s^{-1}\le[(1-\rho)\eps]^{-1}$.

For \eqref{restart-little-o}, fix the data, parameters, and inner
solver choices independently of $\eps$. Each stopping tolerance
then selects an initial segment of the same iteration. The estimate
for $\ell_s$ gives $P_s=\ell_s U_s=O(1)$. We now show that
$\sum_s P_s^2<\infty$. If the first trial at stage $s\ge1$
succeeds, then $\ell_s=\ell_{s-1}$ and $P_s=\rho P_{s-1}$.
If the period increases, the last failed trial gives a lower
bound on the decrease in squared distance to a fixed point
over the accepted period of the exact iteration.

Fix $p\in\Fix T$ and write $d_j=\|b^j-a_s\|$ and
$\Delta_s=\|a_s-p\|^2-\|b^{\ell_s}-p\|^2$. Expanding the square
in $(j+1)b^j=a_s+jQb^{j-1}$ and using nonexpansiveness of $Q$
gives
\[
 (j+1)\|b^j-p\|^2+\frac{j+1}{j}d_j^2
 \le\|a_s-p\|^2+j\|b^{j-1}-p\|^2 .
\]
Summing over $j$ yields
$\sum_{j=1}^{\ell_s}d_j^2\le(\ell_s+1)\Delta_s$.
Moreover, $\sum_s\Delta_s<\infty$. Indeed, replacing $b^{\ell_s}$
by $a_{s+1}$ changes the squared distance by $O(U_s)$ since
the iterates are bounded. The resulting differences telescope
and $\sum_s U_s<\infty$.

At every stage, the exact update and \eqref{eq:exact-displacement} give
\[
 \frac{d_{j+1}}{j+1}
 =\frac{\|Qb^j-a_s\|}{j+2}
 \le\frac{d_j+\omega\cR_T(b^j)}{j+2}
 \le\frac{d_j}{j},\qquad j\ge1 .
\]
Thus $d_j/j$ is nonincreasing. If the period increases, the
last failed trial has length $n=\ell_s/2$. Its endpoint satisfies
$U_{\rm end}>\rho U_s$, so \eqref{acceptance-estimate} gives
$\cR_T(b^n)>cU_s$.
The failed and accepted trials share the same exact sequence.
Using \eqref{eq:exact-displacement} at step $n$ and monotonicity
of $d_j/j$ at the preceding steps gives
\[
 \frac{d_j}{j}\ge\frac{d_n}{n}\ge\frac{\omega}{2}\cR_T(b^n)
 >\frac{\omega c}{2}U_s,\qquad 1\le j\le n .
\]
Summing the resulting bounds on $d_j^2$ yields
\[
 (2n+1)\Delta_s\ge\sum_{j=1}^n d_j^2
 >\frac{\omega^2c^2U_s^2}{24}n(n+1)(2n+1).
\]
Since $P_s=2nU_s$, we obtain $P_s^2\le96\Delta_s/(\omega^2c^2)$.
Combining the two cases gives
\[
 P_s^2\le\rho^2P_{s-1}^2+\frac{96}{\omega^2c^2}\Delta_s,
 \qquad s\ge1 .
\]
Summing over $s$ and using $\rho<1$ and $\sum_s\Delta_s<\infty$
yields $\sum_s P_s^2<\infty$.

It remains to pass from the individual stages to the cumulative
solve count. By \eqref{adaptive-subproblems} and $U_m=\rho^{m-s}U_s$,
$U_mN_{\rm sub}(U_m)\le U_m+4\sum_{s<m}\rho^{m-s}P_s$.
The weighted Cauchy inequality followed by summation over $m$ gives
\[
 \sum_{m\ge1}\left(\sum_{s<m}\rho^{m-s}P_s\right)^2
 \le\left(\frac{\rho}{1-\rho}\right)^2\sum_{s\ge0}P_s^2 .
\]
This proves the first assertion in \eqref{restart-little-o}.
For $U_m\le\eps<U_{m-1}$, the run with tolerance $\eps$ stops
no later than the run with tolerance $U_m$. Hence
$\eps N_{\rm sub}(\eps)\le U_mN_{\rm sub}(U_m)/\rho\to0$.

Finally, the anchors are bounded and $\|a_s-Ta_s\|\le U_s\to0$.
If $a_{s_i}\rightharpoonup p$, expanding
$\|Ta_{s_i}-Tp\|^2\le\|a_{s_i}-p\|^2$ gives $Tp=p$ in the limit.
For any fixed point $p$, the sequence $\|a_s-p\|$ converges
by the monotonicity established above and $U_s\to0$.
For two weak subsequential limits $p,q$, it follows that
$\|a_s-p\|^2-\|a_s-q\|^2$ converges. Its subsequential limits
$\pm\|p-q\|^2$ must agree, so $p=q$. Thus the anchors converge
weakly. Since $d_j/j$ is nonincreasing for $j\ge1$,
$d_j\le j d_1=j\omega\cR_T(a_s)/2\le\omega P_s/2$ for
$0\le j\le\ell_s$. Hence in every trial at stage $s$,
$\|z^j-a_s\|\le\theta U_s+\omega P_s/2\to0$ uniformly in $j$.
The same holds for the outputs since
$\|\widehat z^j-a_s\|\le e+\|z^j-a_s\|+U_s$ and $e=O(U_s)$.
\end{proof}

In fact, both bounds in \eqref{restart-little-o} are sharp
(see Proposition~\ref{prop:restart-sharp}).
Estimating the total APG cost also requires lower bounds on
the tolerances in \eqref{adaptive-budget}.
Corollary~\ref{cor:restart-apg} combines the cost per solve in
Lemma~\ref{lem:distance-apg} with the number of solves in
Theorem~\ref{thm:adaptive-total}.
\begin{corollary}\label{cor:restart-apg}
Under Assumption~\ref{ass:local-bounds},
take the parameters of Algorithm~\ref{alg:restart} with
$e_0,\theta,\chi>0$ and $\theta+2\chi<\rho$. For $0<\eps<1$,
the algorithm with APG meets \eqref{output-accuracy} in
$O(\sqrt{\kappa}\,\eps^{-1}[1+\log(\kappa/\eps)])$ gradient and
proximal evaluations in the worst case. If only the stopping
tolerance $\eps$ varies, the total number of evaluations is
$o(\eps^{-1}\log(1/\eps))$ as $\eps\downarrow0$.
\end{corollary}
\begin{proof}
The initial solve has fixed cost. In subsequent trials,
$\ell\le\ell_s$, $\sup_s\ell_s U_s<\infty$, and $U_s>\eps$.
Thus $H_\ell(j+1)\le\ell_s^2$ in \eqref{adaptive-budget}
gives $e_{s,j}=\Omega(\eps^3)$ and $e_s^{\rm end}>\chi\eps$.
The starting points and exact minimizers are bounded by the
iterate bounds in Theorem~\ref{thm:adaptive-total} and
nonexpansiveness of $T$. Summing \eqref{distance-apg-count}
using \eqref{adaptive-subproblems} and \eqref{restart-little-o}
proves both estimates. Appendix~\ref{app:restart-apg} gives the constants.
\end{proof}

\section{When Halpern averaging reduces computational work}\label{sec:why}

A quadratic model shows how curvature and the initial residual
affect the number of steps needed to reach a common tolerance.
A nonlinear inequality illustrates how these savings carry over
to gradient evaluations with inexact APG solves.

\subsection{How curvature and the initial residual affect averaging}\label{sec:geom}
To isolate the effect of averaging, consider exact steps from
$a=w^0$ for the quadratic program
\begin{equation}\label{quad}
 \min_x \tfrac{\gamma}{2}\|x\|^2\quad\text{subject to}\quad Ax=b,
 \qquad \gamma\ge0 ,
\end{equation}
where $A$ is a matrix or a compact linear operator between real
Hilbert spaces. Both methods use the relaxed map
$Q=(1-\omega)I+\omega T$ of Proposition~\ref{prop:computable}.
Since $\cA(x,y)=(\gamma x+A^*y,b-Ax)$ in \eqref{KKT-op}, both
$T$ and $Q$ are affine. Ordinary iteration gives $Q^k a$.
With anchor $a$ fixed, the Halpern iterate is the mean of
$a,Qa,\ldots,Q^k a$ by induction in \eqref{alg:base}.
Their residual vectors can partly cancel even if their lengths
change little.

Since $w-Tw=(w-Qw)/\omega$, the residual evolves through
differences, in which the constant $b$ cancels. Let $i$ index
the singular pairs $(p_i,u_i)$ of $A$ in orthonormal systems, with
$Ap_i=\sigma_i u_i$, $A^*u_i=\sigma_i p_i$, and $\sigma_i>0$.
The directions $(p_i,0)$ and $(0,u_i)$ span plane $i$.
For $w=(x,y)$, its coordinates
$[w]_i=(\langle x,p_i\rangle/\sqrt\tau,\langle y,u_i\rangle/\sqrt\beta)^{\mathsf T}$
make the $\cM$-norm on this plane Euclidean. Set
$\alpha=\tau\gamma$ and $\nu_i=\sqrt{\tau\beta}\,\sigma_i$.
On plane $i$, the actions of $\cM^{-1}\cA$, $T$, and $Q$ on
differences are given by
\begin{equation}\label{block}
 G_i=\begin{pmatrix}\alpha&\nu_i\\-\nu_i&0\end{pmatrix},
 \qquad T_i=(I+G_i)^{-1},\qquad Q_i=(1-\omega)I+\omega T_i .
\end{equation}
Indeed, $[\cM^{-1}(\cA(w)-\cA(v))]_i=G_i[w-v]_i$.
Subtracting the identity $v=Tv+\cM^{-1}\cA(Tv)$ from its
counterpart at $w$ gives $[w-v]_i=(I+G_i)[Tw-Tv]_i$.
Thus $[Tw-Tv]_i=T_i[w-v]_i$ and $[Qw-Qv]_i=Q_i[w-v]_i$.

The data $b$ enter through the initial residual component
$d_i=[a-Ta]_i$. Taking $v=Qw$ and dividing by $\omega$ gives
$[Qw-T(Qw)]_i=Q_i[w-Tw]_i$. Since $I-T$ is affine, the
residual vector at the mean is the mean of the residual vectors.
After $k$ steps the components on plane $i$ are therefore
\begin{equation}\label{mean}
 \underbrace{Q_i^k d_i}_{\text{ordinary}},\qquad
 \underbrace{\frac{d_i+Q_i d_i+\cdots+Q_i^k d_i}{k+1}}_{\text{Halpern}}
 =g_k(Q_i)d_i,\qquad
 g_k(z)=\frac1{k+1}\sum_{j=0}^k z^j .
\end{equation}
Here $Q_i^0=I$.

Let $k_{\rm P}$ and $k_{\rm H}$ count the steps until ordinary
and Halpern iteration, respectively, first reach
$\cR_T(w^k)\le\rho U$, where $U\ge\cR_T(a)$. Let $\nu$ be a lower
bound on $\nu_i$ for which $d_i\ne0$. If the components with
$\nu_i\le K\nu$ alone exceed the target in norm, both methods
must reduce them.

\begin{theorem}\label{thm:direction}
Fix $0<\omega<2$, $0<\rho<1$, $K\ge1$, $C>0$, $0<\alpha_*<2$,
and $\delta>0$. Consider a family of problems \eqref{quad}
indexed by $\nu\downarrow0$ with
$0\le\alpha\le\alpha_*\nu$. Suppose $a-Ta$ lies in the closed
span of the singular planes, $\nu\le\nu_i\le C$ whenever
$d_i\ne0$, and $0<\cR_T(a)\le U$. If
\begin{equation}\label{share}
 \left(\sum_{\nu_i\le K\nu}\|d_i\|^2\right)^{1/2}
 \ge(\rho+\delta)U ,
\end{equation}
then, with exact solves,
\[
 k_{\rm H}=\Theta(\nu^{-1}),\qquad
 k_{\rm P}=\Theta((\alpha+\nu^2)^{-1}).
\]
\end{theorem}
\begin{proof}
On each plane with $d_i\ne0$, $\|Q_i\|\le1$ and
$(I-Q_i)^{-1}=(I+G_i^{-1})/\omega$. Since $\nu_i\ge\nu$ and
$\alpha\le\alpha_*\nu$, the geometric sum in \eqref{mean} gives
$\|g_k(Q_i)\|\le2\|(I-Q_i)^{-1}\|/(k+1)=O(1/((k+1)\nu))$.
Summing the squared bounds and using $\sum_i\|d_i\|^2\le U^2$
gives $k_{\rm H}=O(1/\nu)$. Conversely, on the planes in \eqref{share},
$\|I-g_k(Q_i)\|\le k\|I-Q_i\|/2=O(k\nu)$, so the residual
exceeds $\rho U$ for sufficiently small $k\nu$.

For ordinary steps, let $W_i$ have diagonal entries $1$ and
off-diagonal entries $\alpha/(2\nu_i)$. Its eigenvalues lie
between $1-\alpha_*/2$ and $1+\alpha_*/2$ on the contributing
planes. By \eqref{block},
\[
 Q_i^{\mathsf T}W_iQ_i=
 \left(1-\frac{\omega[\alpha+(2-\omega)\nu_i^2]}{1+\alpha+\nu_i^2}\right)W_i .
\]
Hence $\|Q_i^k\|\le C_1\exp[-c_1 k(\alpha+\nu_i^2)]$, giving
the upper bound on $k_{\rm P}$. For $u=T_i v$, the squared
norm loss $\|v\|^2-\|Q_i v\|^2$ equals
$2\omega\alpha u_1^2+\omega(2-\omega)\|G_i u\|^2$.
On the planes in \eqref{share} this is at most
$C_2(\alpha+\nu^2)\|v\|^2$ since $\|T_i\|\le1$ and
$\|G_i\|=O(\nu)$. Their squared residual therefore exceeds
$\rho^2U^2$ for sufficiently small $k(\alpha+\nu^2)$.
\end{proof}

Theorem~\ref{thm:direction} gives the step count ratio
\begin{equation}\label{eq:step-ratio}
 \frac{k_{\rm P}}{k_{\rm H}}=\Theta\left(\frac{\nu}{\alpha+\nu^2}\right).
\end{equation}
Thus averaging improves the order precisely when $\alpha=o(\nu)$.
On each plane with $d_i\ne0$ and $\nu_i\le K\nu$,
scaling by $W_i^{1/2}$ gives a
rotation angle $\Theta(\nu)$ and a fractional loss of length
$\Theta(\alpha+\nu^2)$ per ordinary step. For $\alpha=o(\nu)$,
the residual turns before it shrinks appreciably (Appendix~\ref{app:quadratic}).

Take $A=\operatorname{diag}(1,h)$, $0<h<1$, $b=y^0=0$, and
$\tau=\beta=\omega=1$. Each run targets half its initial residual
$U=\cR_T(a)$. For $x^0=(0,0.1)^{\mathsf T}$, $\|d_2\|=U$, so
\eqref{share} holds with $\nu=h$, $K=1$, and $\rho=\delta=1/2$.
For $\gamma=0$, $Q_2$ rotates the residual by $\varphi=\arctan h$
and scales its length by $\cos\varphi$.

\begin{figure}[!htbp]
\centering
\includegraphics[width=.94\linewidth]{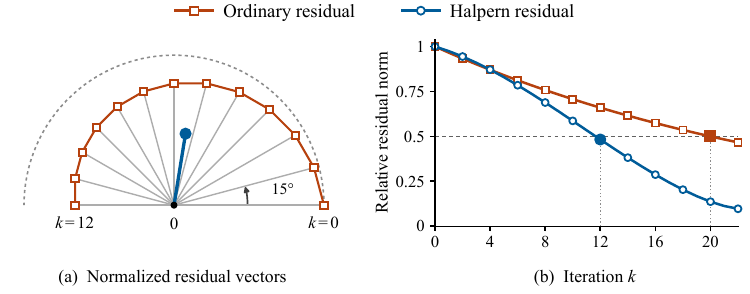}
\caption{Halpern averaging for $h=\tan(\pi/12)$.
(a) Each ordinary step rotates the residual by $15^\circ$ and
shortens it by about $3.4\%$. By \eqref{mean}, the blue vector
$g_{12}(Q_2)d_2/U$ is the average of the 13 vectors
$Q_2^j d_2/U$ ending at the orange squares.
(b) At step 12 the mean has norm $0.483$ and the last
ordinary vector has norm $0.660$. Halving the residual takes
12 steps with averaging and 20 without it.}
\label{fig:rotation}
\end{figure}

\begin{figure}[!htbp]
\centering
\includegraphics[width=.453\linewidth]{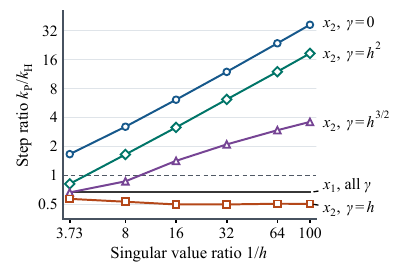}\hspace{.035\linewidth}%
\includegraphics[width=.453\linewidth]{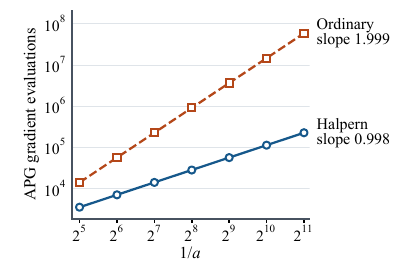}
\caption{Left, ratios above one favor Halpern averaging. For the $x_2$
start, \eqref{eq:step-ratio} predicts growth of order $1/h$ for
$\gamma=0$ or $h^2$, $1/\sqrt h$ for $\gamma=h^{3/2}$, and a
bounded ratio for $\gamma=h$.
Right, APG gradient evaluations for the family \eqref{scalar} with
$d=1/4$ and $\eps=ad/8$. Lines show power law fits.}
\label{fig:work}
\end{figure}

Figure~\ref{fig:work} (left) reduces $h$ to $0.01$ to separate
$\gamma=h^2$ and $\gamma=h$ by a factor of 100.
For $x^0=(0.1,0)^{\mathsf T}$, $d_2=0$ and the step counts
remain $(2,3)$. For the $x_2$ start, \eqref{eq:step-ratio}
gives $k_{\rm P}/k_{\rm H}=\Theta(h/(\gamma+h^2))$.
At $\gamma=0$ the ratio rises from $20/12$ in
Figure~\ref{fig:rotation} to $36.87$. Raising $\gamma$ to $h$
reduces it to $0.51$, consistent with a bounded ratio.

\subsection{APG cost for a family of nonlinear programs}\label{sec:nonlinear}
Theorem~\ref{thm:direction} compares exact steps. To see whether
the savings persist when APG solves each subproblem inexactly,
consider the family indexed by $a>0$
\begin{equation}\label{scalar}
 \min_{|x|\le2}\ \tfrac12(ax-2)^2
 \quad\text{subject to}\quad g_a(x)=\tfrac12(ax+1)^2-\tfrac12\le0 .
\end{equation}
At the KKT pair $w^*=(0,2)$, $g_a'(0)=a$ and the Lagrangian
curvature is $3a^2$. Thus $J\cA(w^*)$ equals $G_i$ in
\eqref{block} with $\nu_i=a$ and $\alpha=3a^2=o(a)$.
Near $w^*$, each exact ordinary step rotates the error by
$\Theta(a)$ and reduces its norm by a fraction $\Theta(a^2)$.
At $a_0=(d,2)$ with fixed $0<d\le1/4$, the initial KKT residual
is asymptotic to $ad$. Thus $\eps=ad/8$ gives comparable relative
accuracy across the family. To isolate the effect of averaging,
both methods use the same rules for restarting and setting tolerances.

\begin{proposition}\label{prop:matched-work}
Fix $0<d\le1/4$. For each problem \eqref{scalar}, run
Algorithm~\ref{alg:restart} with $a_0=(d,2)$, $\eps=ad/8$,
$\tau=\beta=\omega=1$, $\rho=1/2$, $\theta=1/8$, $\chi=1/16$,
$\ell_{\rm init}=4$, $e_0=ad/16$, and APG with $L=1+18a^2$.
As $a\downarrow0$, RH uses $O(a^{-1})$ gradient and proximal
evaluations. Replacing the Halpern update
by the ordinary step $z^{j+1}=\widehat z^j$ requires
$\Omega(a^{-2})$ evaluations of each type.
\end{proposition}
\begin{proof}[Proof sketch]
Since $U_0\le16\eps$, RH needs at most four stages.
By \eqref{acceptance-estimate}, doubling the period gives
$O(a^{-1})$ solves, including retries. Each tolerance in
\eqref{adaptive-budget} is $\Omega(a^3d)$. The projected gradient
step contracts by a factor $O(a^2)$, so one APG block gives
$\|r_x\|=O(a^6d)$ and suffices for small $a$.

For ordinary steps, count only updates in trials that set a new
anchor or terminate the algorithm. Let $n$ be this count plus
one for the final solve. By nonexpansiveness and
\eqref{adaptive-budget}, the output lies within $9\eps$ of
$T^n a_0$. For $n\le1/(20a^2)$, its
distance from $w^*$ is at least
$(1+10a^2)^{-n/2}d-9\eps>d/2$. Its KKT residual would then
exceed $ad/4=2\eps$, contradicting the stopping test.
Appendix~\ref{app:nonlinear} gives the full proof.
\end{proof}

In Figure~\ref{fig:work} (right), both methods used seven gradient
evaluations per solve for $1/a=2^m$, $m=5,\ldots,11$. Halving $a$
roughly doubled the total for RH and quadrupled it for ordinary
steps, consistent with Proposition~\ref{prop:matched-work}.

\section{Adaptive restart for linear inverse problems}\label{sec:periods}
Section~\ref{sec:why} explains how residuals cancel in a Halpern
average. Here we separate the effect of updating the anchor from
that of adapting the period. Consider $Ax=b$ in \eqref{quad} with
$\gamma=0$, where $A\colon\mathcal X\to\mathcal Y$ is compact and
injective between real Hilbert spaces and $b=Ax^*$ is fixed.
We use exact solves, $w^0=0$, and $\tau=\beta=\omega=1$.
For RH, $\ell_{\rm init}=4$ and $\rho=1/2$.

\subsection{Fixed and restarted Halpern iteration}\label{sec:inverse-cost}
Let $\sigma_j>0$ denote the singular values of $A$, with right
and left singular vectors $p_j$ and $u_j$ satisfying
$Ap_j=\sigma_j u_j$ and $A^*u_j=\sigma_j p_j$. Since $A$ is
compact and injective, we can choose $(p_j)$ as an orthonormal
basis of $\mathcal X$. Then $(u_j)$ is an orthonormal basis of
the closure of the range of $A$ in $\mathcal Y$.

On plane $j$ of Section~\ref{sec:geom}, an ordinary step applies
the same matrix to the error relative to $(x^*,0)$ and to
the residual. Setting $\alpha=0$ and $\nu_j=\sigma_j$ in
\eqref{block} gives
\[
 Q_j=T_j=\frac{1}{1+\sigma_j^2}
 \begin{pmatrix}1&-\sigma_j\\ \sigma_j&1\end{pmatrix}
 =\cos\varphi_j
 \begin{pmatrix}\cos\varphi_j&-\sin\varphi_j\\
                 \sin\varphi_j& \cos\varphi_j\end{pmatrix},
 \quad \varphi_j=\arctan\sigma_j .
\]
As $\sigma_j\to0$, the rotation angle is $\varphi_j\sim\sigma_j$
and the relative decrease in length is $1-\cos\varphi_j\sim\sigma_j^2/2$.
In $\Theta(\sigma_j^{-1})$ steps the residual can therefore turn
through a fixed angle with little change in length.

To track successive averages, identify $[w]_j=(x_j,y_j)^{\mathsf T}$
with $z_j=x_j+\mathrm i y_j$, where $\mathrm i^2=-1$ and
$\operatorname{Re}(z_j)=x_j$. Then $Q_j$ and $g_\ell(Q_j)$ multiply
$z_j$ by $r_j=(1-\mathrm i\sigma_j)^{-1}$ and $g_\ell(r_j)$,
respectively. For $x_j^*=\langle x^*,p_j\rangle$, the
initial residual component is $d_j=-(1-r_j)x_j^*$.
To quantify the contribution of slowly rotating directions, let
$H(t)$ be the squared norm of the initial residual restricted to
$\sigma_j\le t$. In this subsection, assume
\begin{equation}\label{tail}
 H(t)=\sum_{\sigma_j\le t}|d_j|^2
 =\sum_{\sigma_j\le t}\frac{\sigma_j^2}{1+\sigma_j^2}|x_j^*|^2
 \asymp t^q\quad(t\downarrow0),\qquad q>2 .
\end{equation}
A smaller $q$ means slower decay of this contribution as $t\downarrow0$.
Let $M(t)=\sum_{\sigma_j\le t}|x_j^*|^2$. Since
$x^*\in\mathcal X$, we have $H(t)/t^2\le M(t)\to0$, so
\eqref{tail} requires $q>2$. To compare \eqref{tail} with standard
spectral tail bounds \cite{AndreevEtAl2015,HohageWeidling2017}, consider
the classical H\"older source condition $x^*=(A^*A)^\mu v$,
$v\in\mathcal X$ \cite{Kindermann2021}. For $\mu=(q-2)/4$, it gives
$H(t)\le t^q\sum_{\sigma_j\le t}|\langle v,p_j\rangle|^2=o(t^q)$.
The source condition at this exponent thus excludes the lower
bound in \eqref{tail}. Theorem~\ref{thm:rh} uses that bound
to prove that RH requires $\Omega(\eps^{-2/q})$ solves.
Arbitrarily small singular values contribute, so
Theorem~\ref{thm:direction} does not apply and $|1-r_j|\to0$
rules out a local error bound.

\begin{proposition}\label{prop:fixedinverse}
For exact data satisfying \eqref{tail}, let $N_{\rm P}$ and
$N_{\rm H}$ count ordinary and fixed-anchor Halpern solves,
respectively, through the first test with $\cR_T(w^k)\le\eps$.
Testing at every iterate gives
\[
 N_{\rm P}=\Theta(\eps^{-4/q}),\qquad
 \eps N_{\rm H}\longrightarrow\|x^*\|\quad(\eps\downarrow0).
\]
\end{proposition}
\begin{proof}
For ordinary steps, $\cR_T(w^k)^2=\sum_j(1+\sigma_j^2)^{-k}|d_j|^2$.
The terms with $\sqrt k\,\sigma_j\le1$ contribute at least
$e^{-1}H(k^{-1/2})$. For the upper bound, note that for $p>q$,
\[
 \sum_j\frac{|d_j|^2}{(1+s\sigma_j)^p}
 \le H(1/s)+\sum_{m\ge0}2^{-mp}H(2^{m+1}/s)=O(s^{-q})
\]
by \eqref{tail}. Take $s=\sqrt k$ and use
$(1+\sigma_j^2)^{-k}\le e^{-k\sigma_j^2/(1+\|A\|^2)}
\le C_p(1+\sqrt k\,\sigma_j)^{-p}$. Thus
$\cR_T(w^k)^2\asymp k^{-q/2}$.

For a fixed anchor, \eqref{mean} and dominated convergence give
\[
 (k+1)^2\cR_T(w^k)^2
 =\sum_j|1-r_j^{k+1}|^2|x_j^*|^2\longrightarrow\|x^*\|^2 .
\]
Since every finite residual is positive, $k=N_{\rm H}-1\to\infty$.
Now $\cR_T(w^k)\le\eps<\cR_T(w^{k-1})$ gives the limit.
\end{proof}

A fixed anchor improves the exponent only for $2<q<4$. After
restart the average acts on the remaining error. At target $U_s$,
$H(t)^{1/2}\asymp U_s$ for $t=U_s^{2/q}$. A component with
$\sigma_j\asymp t$ needs order $1/t$ steps to turn through a fixed
angle. RH selects the period from residual tests without knowing
the regularity exponent $q$. For noisy data we also bound the
reconstruction error (see Sun and Zhang~\cite{SunZhang2025Inverse}
for related bounds from boundary measurements).

\begin{theorem}\label{thm:rh}
Assume \eqref{tail}, $\|b^\delta-b\|\le\delta$, and
$\eps\ge\lambda\delta$ for fixed $\lambda>1$. Apply RH to
$Ax=b^\delta$. Let $L$ be the final period and $N_{\rm RH}$ count
the initial solve and $\ell+1$ solves per trial of length $\ell$,
including failures. Uniformly over admissible noise as $\eps\downarrow0$,
\begin{equation}\label{rh-rate}
 N_{\rm RH}=\Theta(\eps^{-2/q}),\qquad
 L=\Theta(N_{\rm RH}),\qquad
 \|x^\delta_{\rm out}-x^*\|=O(\eps^{1-2/q}).
\end{equation}
The error is $\Theta(\eps^{1-2/q})$ for exact data and also
for every admissible perturbation when $2<q\le4$.
\end{theorem}
\begin{proof}
For reference, apply the periods and restart decisions for $b^\delta$
to $b$. On plane $j$, set $b_j^\delta=\langle b^\delta,u_j\rangle$.
The map $z_j\mapsto r_j(z_j-\mathrm i b_j^\delta)$ fixes
$b_j^\delta/\sigma_j$ even for inconsistent data. At stage $s$,
let $\ell$ be the current trial length and $\ell_k$ the accepted
period at stage $k<s$. Failed trials leave the anchor unchanged,
so the product at the current endpoint is
$P_j=\bigl(\prod_{k=0}^{s-1}g_{\ell_k}(r_j)\bigr)g_\ell(r_j)$.
By \eqref{mean}, the endpoint center is $z_j=(1-P_j)b_j^\delta/\sigma_j$
and the test solve gives $\widehat z_j=(1-m_j)b_j^\delta/\sigma_j$
with $m_j=r_jP_j$. Since $r_j-1=\mathrm i\sigma_jr_j$,
\begin{equation}\label{noisyfilter}
 z_j-\widehat z_j=\mathrm i m_j b_j^\delta,\qquad
 \widehat x_j=\operatorname{Re}(\widehat z_j)
 =\bigl(1-\operatorname{Re}(m_j)\bigr)b_j^\delta/\sigma_j .
\end{equation}
Since $|m_j|\le1$ and the residual on $\ker A^*$ equals the
corresponding data component, the two residual vectors differ
by at most $\delta$. Summing $|x_j^*|^2=(1+\sigma_j^{-2})|d_j|^2$
by parts and applying \eqref{tail} gives
\begin{equation}\label{mass}
 M(t)=(1+t^{-2})H(t)+2\int_0^t H(u)u^{-3}\,du\asymp t^{q-2}.
\end{equation}
The reference anchor has residual at most $U_s+\delta$ and
multiplier in the closed span of $(u_j)$. Each error
component has norm at most $|x_j^*|$ since $|g_\ell(r_j)|\le1$.
Using $|1-r_j|^{-2}\le1+t^{-2}$ for $\sigma_j>t$ and taking
$t=U_s^{2/q}$ bounds the distance $D_s$ to $(x^*,0)$ by
\[
 D_s^2\le M(t)+(1+t^{-2})(U_s+\delta)^2=O(U_s^{2-4/q}).
\]
By \eqref{eq:exact-displacement} the noisy endpoint satisfies
$U_{\rm end}\le2D_s/(\ell+1)+\delta$.
The target $\max\{\eps,\rho U_s\}$ exceeds $\delta$ by at least
$(1-1/\lambda)\rho U_s$, so $\ell\ge C_\lambda U_s^{-2/q}$
suffices. This threshold increases with $s$, so doubling after
failure costs $O(U_s^{-2/q})$ solves per stage, including retries
and tests. Thus $N:=N_{\rm RH}\le1+C\sum_{U_s>\eps}U_s^{-2/q}
=O(\eps^{-2/q})$.

The lower bound holds for any choice of periods. At termination,
set $L=\max(\{\ell\}\cup\{\ell_k:0\le k<s\})$, so $L=\ell$ for RH.
For integers $h\ge0$,
$2(1-\operatorname{Re}(r_j^h))=1-|r_j|^{2h}
+|1-r_j^h|^2\le h(h+1)\sigma_j^2$. Averaging over each period
gives
\begin{equation}\label{realpower}
 \begin{aligned}
 1-|P_j|
 &\le \sum_{k=0}^{s-1}(1-|g_{\ell_k}(r_j)|)+(1-|g_\ell(r_j)|)\\
 &\le \frac{\sigma_j^2}{6}
 \left[\sum_{k=0}^{s-1}\ell_k(\ell_k+2)+\ell(\ell+2)\right]
 \le NL\sigma_j^2/2 .
 \end{aligned}
\end{equation}
Thus $|P_j|\ge1/2$ for $\sigma_j\le(NL)^{-1/2}$. At termination
the reference residual is at most $\eps+\delta$, so
\begin{equation}\label{eq:period-lower}
 \tfrac14 H((NL)^{-1/2})\le(\eps+\delta)^2 .
\end{equation}
Since $H(t)>0$ for $t>0$, $NL\to\infty$. The lower bound in
\eqref{tail} now gives $NL=\Omega(\eps^{-4/q})$. With $L\le N=O(\eps^{-2/q})$,
this yields $L\asymp N\asymp\eps^{-2/q}$.

For reconstruction, $m_j$ is a convex combination of powers
$r_j^h$ with $1\le h\le N$. Hence $|1-m_j|\le N\sigma_j$,
and \eqref{noisyfilter} bounds the change in the output by
$N\delta$. The squared reference error is at most
$M(t)+(\eps+\delta)^2/t^2$. Taking $t=\eps^{2/q}$ proves
the upper bound. For exact data, $\operatorname{Re}(m_j)\ge1/2$
on $\sigma_j\le1/(2N)$ gives squared error at least $M(1/(2N))/4$.

For $2<q\le4$, divide $\sigma_j\le1/(2N)$ into bands
$t/D<\sigma_j\le t$, $t=D^{-i}/(2N)$. By \eqref{mass}, for large
fixed $D$ the reference error on each band is at least $ct^{(q-2)/2}$.
On one of the first $K$ bands ($i=0,\ldots,K-1$), the noise norm is at most
$\delta/\sqrt K$. Since $1-\operatorname{Re}(m_j)\le N^2\sigma_j^2$,
the change there is at most $N^2t\delta/\sqrt K=O(t^{(q-2)/2}/\sqrt K)$.
Fixing $K$ sufficiently large gives the lower bound (Appendix~\ref{app:recovery}).
\end{proof}

\begin{figure}[!htbp]
\centering
\includegraphics[width=.87\linewidth]{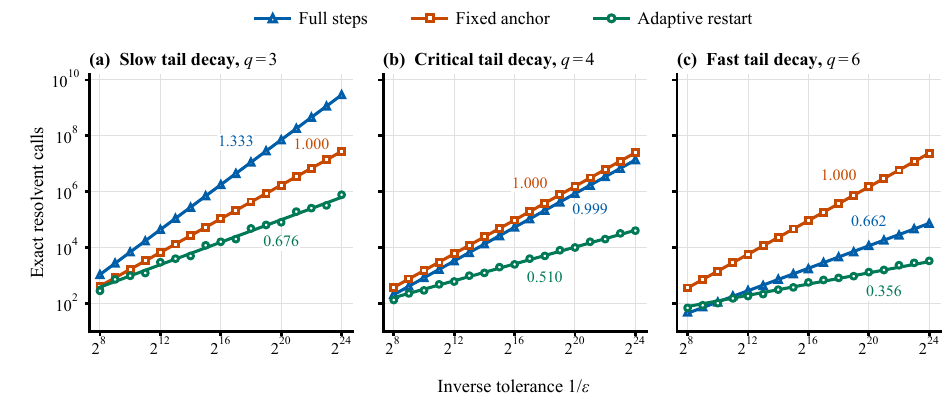}
\caption{Harmonic continuation. Lines give the predicted slopes
$4/q$, $1$, and $2/q$ for ordinary steps, a fixed anchor, and RH.
Numbers give fitted slopes. RH has the smallest exponent in all
three cases.}\label{fig:harmonic}
\end{figure}

Figure~\ref{fig:harmonic} tests these rates for harmonic continuation
from radius $1/2$ to the unit circle. For even boundary data,
$\sigma_j=2^{-j}$, $j\ge0$. Take
$|d_j|^2=(1-2^{-q})2^{-qj}$ and $\eps=2^{-m}$, $m=8,\ldots,24$.
For $q=3,4,6$, the fitted RH exponents are $0.676$, $0.510$, and
$0.356$, close to $2/3$, $1/2$, and $1/3$ (Appendix~\ref{app:inverse}).

\subsection{Adaptive versus preset restart periods}\label{sec:period-comparison}
Under \eqref{tail}, restart reduces the exponent for exact data
from $1$ to $2/q$ (Proposition~\ref{prop:fixedinverse} and
Theorem~\ref{thm:rh}). To isolate the effect of period selection,
fix the cycle lengths $L_s\ge1$ independently of the data and
tolerance. A preset method restarts at every endpoint unless
it stops. Preset doubling uses $L_s=4\cdot2^s$ for $s\ge0$.
RH also starts with four steps. It retains the period after
acceptance and doubles it on a retry from the same anchor.
Both methods count one initial solve and $\ell+1$ solves per
trial of length $\ell$, including the endpoint test.

\begin{theorem}\label{thm:periods}
Assume exact data and let $\eps\downarrow0$.
\begin{enumerate}[label=\textup{(\roman*)},leftmargin=*,nosep]
\item Under \eqref{tail}, RH and preset doubling both require
$\Theta(\eps^{-2/q})$ solves.
\item For a nonzero finite expansion ($x_j^*=0$ for all large $j$),
RH uses bounded periods and takes $\Theta(\log(1/\eps))$ solves.
Preset doubling takes $\exp(\Theta(\sqrt{\log(1/\eps)}))$ solves.
\item Suppose a nondecreasing preset schedule takes $O(\eps^{-2/q})$
solves for one solution satisfying \eqref{tail}. For each nonzero
finite expansion with the same operator, it requires at least
$\exp(c\sqrt{\log(1/\eps)})$ solves for some $c>0$ and all
sufficiently small $\eps$.
\end{enumerate}
\end{theorem}
\begin{proof}
\textup{(i)} The RH bound follows from Theorem~\ref{thm:rh}.
Fix an integer $p>q/2$. At an endpoint reached after $N$ solves,
the last $p$ periods of preset doubling are each of order $N$
for large $N$.
Since $|g_\ell(r_j)|\le\min\{1,2/[(\ell+1)|1-r_j|]\}$, the product
of these factors has modulus at most $C_p(1+N\sigma_j)^{-p}$.
Summing as in Proposition~\ref{prop:fixedinverse} gives squared
residual $O(N^{-q})$. Consecutive endpoint costs have bounded ratio.
For the lower bound, \eqref{eq:period-lower} gives
$NL=\Omega(\eps^{-4/q})$ with longest period $L\le N$.

\textup{(ii)} On a finite expansion, $|r_j|\le r_*<1$ on all
contributing directions. Thus $|g_\ell(r_j)|\asymp1/(\ell+1)$ uniformly.
All sufficiently long periods reduce the residual by at least half.
Hence RH uses bounded periods, with contraction factors bounded
away from zero and one. After $s$ periods, doubling gives residual
$\exp(-\Theta(s^2))$ at a cost of $\Theta(2^s)$ solves.

\textup{(iii)} Under \eqref{tail}, let $R_s$ be the residual
after $N_s=1+\sum_{i=0}^s(L_i+1)$ solves. The assumed cost bound
gives $R_s\to0$, and $0<|g_\ell(r_j)|<1$ gives strict decrease.
At $\eps=R_s$, the first successful endpoint is $s$ and the
longest period is $L_s$. Thus $N_sL_s=\Omega(R_s^{-4/q})$ by
\eqref{eq:period-lower}. Since $N_s=O(R_s^{-2/q})$,
$L_s\ge c_0N_s$ eventually for some $0<c_0<1$. Hence
$N_{s-1}\le(1-c_0)N_s$ and $s=O(\log N_s)$.
For a nonzero finite expansion, $N_s$ is unchanged and each
factor through cycle $s$ has modulus at least $1/(CN_s)$ by
\textup{(ii)}. At the first successful endpoint,
$\log(1/\eps)\le(s+1)\log(CN_s)+O(1)=O((\log N_s)^2)$.
\end{proof}

\begin{remark}\label{rem:mixed}
If periods may decrease, a preset schedule can attain both rates in
Theorem~\ref{thm:periods}. In round $k\ge0$, use $2^k$ periods of
length four and one of length $4\cdot2^k$. At cost $\Theta(2^k)$,
the short periods give geometric decay on finite expansions.
Under \eqref{tail}, the last $p>q/2$ long periods give the upper
bound in part~\textup{(i)}. The lower bounds follow from
\eqref{eq:period-lower} and $-\log|g_\ell(r_j)|=O(\ell)$ on finite expansions.
\end{remark}

\begin{figure}[!htbp]
\centering
\includegraphics[width=.85\linewidth]{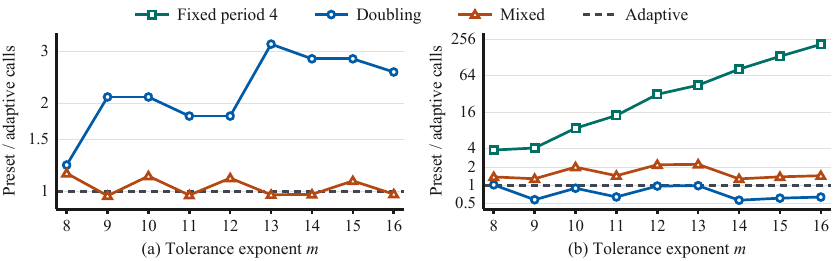}
\caption{Preset solve count divided by the RH count at $\eps=2^{-m}$.
(a) RH keeps period four for the sine source.
(b) Doubling costs less at eight of nine tolerances for the
discontinuous source. Remark~\ref{rem:mixed} defines the mixed schedule.}\label{fig:schedules}
\end{figure}

Figure~\ref{fig:schedules} illustrates both cases of
Theorem~\ref{thm:periods} for $-b''=\pi^2x$ on $(0,1)$ with
$b(0)=b(1)=0$ and $\sigma_j=j^{-2}$. For $x^*(t)=\sqrt2\sin(\pi t)$,
only $\sigma_1=1$ contributes. Since $|g_4(r_1)|=\sqrt{41}/20<1/2$,
RH keeps period four. At $\eps=2^{-16}$ it takes $51$ solves,
while preset doubling reaches period $64$ and takes $130$.
For $x^*=\bm1_{[1/4,1/2]}$, $q=5/2$ (Appendix~\ref{app:inverse}), so both
counts grow as $\eps^{-4/5}$. Both reach period $8192$ at this
tolerance. RH takes $25\,678$ solves and doubling takes $16\,393$.
Failed trials account for $8199$ solves, or $88\%$ of the difference.

\begin{remark}\label{rem:equal}
For exact data under \eqref{tail} with $2<q<4$, both RH and a
fixed anchor give reconstruction error $\Theta(N^{-(q-2)/2})$
after $N=N_{\rm RH}(\eps)$ solves by \eqref{rh-rate} and
Appendix~\ref{app:recovery}, respectively. At $25\,678$ solves for the
discontinuous source, the fixed anchor misses the residual target
but gives a smaller error than RH, $0.03864$ versus $0.04695$.
\end{remark}

For the same source with inconsistent data and $\eps=3\delta$,
Figure~\ref{fig:noisy} gives slopes $0.815$ for the solve count and $-0.200$
for the error against $1/\delta$, close to $4/5$ and $-1/5$
in \eqref{rh-rate}.

\subsection{Sharpness of the restart bounds for fixed data}\label{sec:sharpness}
Theorems~\ref{thm:rh} and~\ref{thm:periods} give RH a cost of
$\Theta(\eps^{-2/q})$ under \eqref{tail} and logarithmic cost for
nonzero finite expansions. Letting $q\downarrow2$ changes the data.
To test the sharpness of \eqref{restart-little-o} in
Theorem~\ref{thm:adaptive-total}, we vary only $\eps$.
In infinite dimensions, a fixed solution can involve arbitrarily
small singular values without satisfying \eqref{tail}.

\begin{proposition}\label{prop:restart-sharp}
On the space of square-summable real sequences, let
$(Ax)_j=2^{-j}x_j$, $j\ge1$. For exact data $b=Ax^*\ne0$, write
$N_b(\eps)=N_{\rm RH}(\eps)$, $S_b(\eps)=\eps N_b(\eps)$,
and $U_m=2^{-m}U_0$.
\begin{enumerate}[label=\textup{(\roman*)},leftmargin=*,nosep]
\item For $x_j^*=1/(\sqrt j\,\log(j+1))$, $S_b(\eps)\to0$
but $S_b(\eps)/\eps^\eta\to\infty$ for every $\eta>0$ as
$\eps\downarrow0$. Thus $N_b(\eps)$ is not $O(\eps^{-1+\eta})$ for any $\eta>0$.
\item For the same $b$, the summability exponent in
\eqref{restart-little-o} is sharp. For $p>0$,
$\sum_{m\ge1}S_b(U_m)^p<\infty$ if and only if $p\ge2$.
\item No common decay rate holds for $S_b$. For every
$h\colon(0,1)\to(0,\infty)$ with $h(\eps)\to0$ as $\eps\downarrow0$,
there is a fixed nonzero $b\in\operatorname{ran}A$ such that
$\limsup_{\eps\downarrow0}S_b(\eps)/h(\eps)=\infty$.
\end{enumerate}
\end{proposition}
\begin{proof}
The operator $A$ is compact and injective. Set $N=N_b(\eps)>1$
for $0<\eps<U_0$. The estimate \eqref{realpower} holds without
\eqref{tail}. Since $L\le N$, it gives $1-|P_j|\le N^2 4^{-j}/2$.
The stopping test $\eps\ge|P_jd_j|$ therefore implies
\begin{equation}\label{eq:coordinate-cost}
 N\le2^j\quad\Longrightarrow\quad
 \eps\ge\tfrac12|d_j|
 =\frac{2^{-j}|x_j^*|}{2\sqrt{1+4^{-j}}}
 \ge\frac{2^{-j}|x_j^*|}{2\sqrt2}.
\end{equation}

\textup{(i)} The integral test gives $\sum_j|x_j^*|^2<\infty$.
Take $j=\lceil\log_2 N\rceil$. Since $N>2^{j-1}$,
\eqref{eq:coordinate-cost} gives
$S_b(\eps)\ge1/(4\sqrt{2j}\,\log(j+1))$.
By \eqref{restart-little-o}, $S_b(\eps)\to0$, so
$j\le\lceil\log_2(1/\eps)\rceil$ eventually.
Thus the lower bound divided by $\eps^\eta$ tends to infinity.

\textup{(ii)} At $\eps=U_m$, $N/2^m=S_b(U_m)/U_0\to0$,
so $j\le m$ eventually. For $0<p<2$, the series thus dominates
a positive multiple of $\sum_{m\ge2}m^{-p/2}(\log(m+1))^{-p}$,
which diverges. For $p\ge2$, square summability in
\eqref{restart-little-o} suffices since $S_b(U_m)\to0$.

\textup{(iii)} Given $h$, choose strictly increasing integers $j_k\ge1$
so that $\eps_k=2^{-j_k}/(4k)$ satisfies $h(\eps_k)\le k^{-2}$.
Set $x_{j_k}^*=1/k$ and all other entries to zero.
This square-summable sequence fixes $b=Ax^*$ for all $k$.
Since $\eps_k<2^{-j_k}/(2\sqrt2\,k)$, \eqref{eq:coordinate-cost}
forces $N_b(\eps_k)>2^{j_k}$ for all large $k$.
Hence $S_b(\eps_k)/h(\eps_k)>k/4$.
\end{proof}

\section{Numerical experiments}\label{sec:experiments}
We test the bounds in Section~\ref{sec:convergence} on a fixed nonlinear problem
and compare solvers. All runs used double precision in Anaconda
Python 3.13.5 (Windows 11, Intel Core Ultra 7 165H, 32~GB RAM).
Each application of $A$ or $A^*$ counts as half an operator
pair, including inner solves and stopping tests.

\subsection{Convergence on a fixed nonlinear problem}\label{sec:rate-tests}
To test Theorem~\ref{thm:adaptive-total} and \eqref{base-computable-rate},
we vary only $\eps$ in the fixed problem
\[
 \min_{|x|\le2}\ \tfrac12(ax-2)^2
 \quad\text{subject to}\quad \tfrac12(ax+1)^2\le\tfrac12,
 \qquad a=1/32 .
\]
The start $(d,2)$ with $d=1/4$ is at distance $D_0=d$ from
the KKT pair $(0,2)$. Both runs use $\tau=\beta=\omega=1$ and
APG with $L=1+18a^2$. RH uses $e_0=ad/16$ and
$(\rho,\theta,\chi,\ell_{\rm init})=(1/2,1/8,1/16,4)$.
For the fixed anchor, $\eta=e_0(1+\log 2)/\log 2$ matches
the initial tolerance. Both counts include initialization.
Thereafter RH tests each endpoint and the fixed-anchor method
tests each solve.

\begin{figure}[!htbp]
\centering
\includegraphics[width=.453\linewidth]{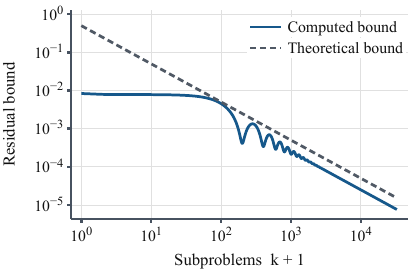}\hspace{.035\linewidth}%
\includegraphics[width=.453\linewidth]{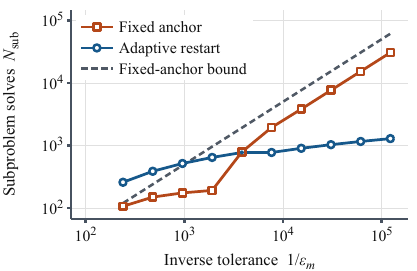}
\caption{Left, the fixed-anchor residual bound $U(w^k,e_k)$
and the estimate $(2d+\eta)/(k+1)$. Right, solve counts at
$\eps_m$ with and without restart. The dashed line gives the
fixed-anchor bound $\lceil(2d+\eta)/\eps_m\rceil$.}
\label{fig:fixedrun}
\end{figure}

In Figure~\ref{fig:fixedrun} (left), all $32\,768$ values of
$U(w^k,e_k)$ satisfy \eqref{base-computable-rate}, with fitted
log-log slope $-0.998$. The right panel gives solve counts at
$\eps_m=2^{-m}U_0$. Five failed RH trials cost 129 solves before
the period settles at 128. RH takes 259 solves versus 107 at
$m=1$ but fewer for $5\le m\le10$. At $m=10$, restart reduces
solves from $30\,618$ to $1\,291$ and gradient evaluations
from $427\,476$ to $9\,037$.
Consistent with \eqref{restart-little-o}, the scaled RH count
$\eps_m N_{\rm sub}(\eps_m)$ decreases toward zero, from $1.083$
at $m=1$ to $0.01054$ at $m=10$ and $1.48\times10^{-6}$ at
$m=24$. Appendix~\ref{app:reset} isolates the effect of resetting the
anchor and index at fixed trial lengths.

\subsection{Solver comparisons}\label{sec:benchmarks}
Network flow and heat source recovery isolate the effect of
anchoring in $\min\{\gamma\|x\|^2/2:Ax=b\}$. Replacing $a_s$
by $z^j$ in Algorithm~\ref{alg:restart} removes only the term
$(a_s-z^j)/(j+2)$. The resulting Restarted relaxed ALM uses
$z^{j+1}=z^j+\omega\frac{j+1}{j+2}(\widehat z^j-z^j)$.
Like RH, it tests at initialization and trial endpoints.
A restart resets the weight to $\omega/2$ and updates the
tolerances. Both use $e_0=1/8$ and the restart parameters in
Section~\ref{sec:rate-tests}. The Plain ALM takes full steps
without restart, uses inner tolerance $\eps/8$, and tests
after every solve. All three start from zero with $\tau=\beta=\omega=1$
and use APG with $L=2+\gamma$.

\begin{figure}[!htbp]
\centering
\includegraphics[width=.85\linewidth]{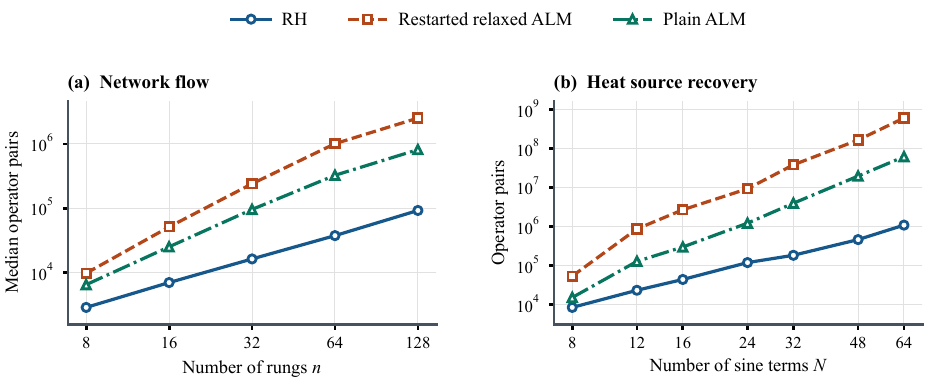}
\caption{(a) Median cost for six loads connecting the first and
last quarters of the ladder. (b) Heat source recovery with $N$
sine terms and full residual tolerance $2\delta_N$.}
\label{fig:linear}
\end{figure}

For network flow, $x$ gives edge flows and $b$ specifies node
injections. Take the incidence matrix of an $n$-rung ladder
divided by $\sqrt6$, $\gamma=10^{-4}$, and $\eps=10^{-3}$.
At $n=128$, anchoring reduces the median cost from $2\,527\,360$
to $92\,376$ operator pairs for loads connecting opposite ends
(Figure~\ref{fig:linear}). Equal and opposite injections on each
rung remove the components associated with small singular values.
The median then falls only from 624 to 552 pairs.

For heat source recovery, $\gamma=0$ and $A$ is diagonal with
entries $1/j^2$ for $1\le j\le N$. The data are
$b_j=x_j^*/j^2$, where $x_j^*$ is the $j$th sine
coefficient of $\bm1_{[1/4,1/2]}$.
If $\delta_N$ bounds the norm of the omitted data, the discrete
tolerance $\sqrt3\delta_N$ ensures a full residual of at most
$2\delta_N$. At $N=64$, the Restarted relaxed ALM uses about
552 times as many operator pairs as RH.
The method of Chambolle and Pock \cite{ChambollePock2011} and
conjugate gradients for least squares (CGLS) \cite{SOLCGLS}
test the KKT residual directly (Appendix~\ref{app:networks}). Both use fewer
operator pairs than RH on all 60 network tests. CGLS solves
the heat system at $N=64$ in $40.5$ pairs.

For image reconstruction, we compare RH with accelerated ALMs
and ADMM variants on $25\times25$ images from Labeled Faces in
the Wild \cite{SkImages,SkLFW}. Given quantized pixel intervals
$[l_i,u_i]$ of width $1/256$, we solve
\[
 \min_{0\le x\le1}\ \bm1^{\mathsf T}x
 \quad\text{subject to}\quad l\le A_a x\le u .
\]
The blur $A_a$ assigns weight $a$ to the central pixel and
$(1-a)/4$ to each of its four neighbors, with zero extension.

Xu17, the accelerated linearized ALM of Xu \cite{Xu2017}, uses
$z=A_a x$ and $l\le z\le u$. He26, the Nesterov-accelerated ALM
of He \cite{He2026Nesterov}, handles the inequalities directly.
Both use APG for inexact solves. The preconditioned ADMM variants
of Sun et al.\ \cite{SunYuanZhangZhao2025} use Halpern averaging
(H-ADMM) or fast KM (F-ADMM). RH-ADMM restarts H-ADMM every
128 steps. For images, RH starts with period one, reuses the
latest primal output within each trial, and tests each output
(Appendix~\ref{app:imaging}).

\begin{figure}[!htbp]
\centering
\includegraphics[width=.81\linewidth]{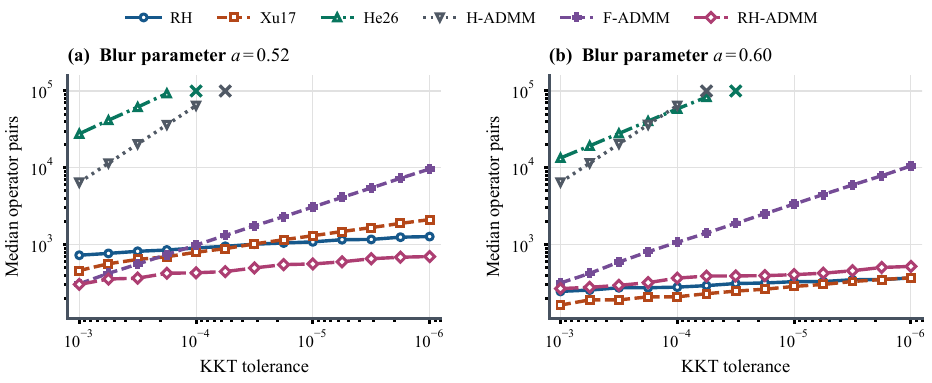}
\caption{Median operator pairs over 180 images versus the common
KKT tolerance $\eps_{\rm img}$ for (a) stronger blur ($a=0.52$)
and (b) milder blur ($a=0.60$). Unsolved cases count as infinite
cost. A cross marks the first tolerance with an infinite median.}
\label{fig:outer}
\end{figure}

We select among 36 settings per method on 20 images at
$a=0.52$, then test both blur levels on the same 90 faces and
90 background patches. All methods start with a zero image and
zero multipliers. The budget is $10^5$ pairs per image.
For a common test across penalties, $\eps_{\rm img}$ bounds
the Euclidean norm of each KKT block in the original units.
At $\eps_{\rm img}=10^{-6}$, RH, Xu17, and RH-ADMM solve all
180 problems at each blur level (Figure~\ref{fig:outer}).
Their respective median costs are $1273.5$, $2118.5$, and
$700$ pairs for $a=0.52$, and $369$, $370.75$, and $521$ for
$a=0.60$. RH thus saves $40\%$ over Xu17 for stronger blur
and nearly ties it for milder blur. The anchor term vanishes
for one-step trials.
RH keeps period one on 159 images under stronger blur and
172 under milder blur. Over all images, RH uses $22.9\%$
and $10.8\%$ more operator pairs in total than the Restarted
relaxed ALM, respectively.

\section{Conclusions}\label{sec:conclusions}
This paper develops an inexact proximal ALM that uses a computable
KKT residual bound to restart Halpern averaging. With all other
inputs fixed, the method requires $o(\eps^{-1})$ subproblem solves
as $\eps\downarrow0$ without a local error bound.
In the quadratic model, averaging saves steps when the dominant
residual components rotate faster than they decay.
For linear inverse problems with compact injective
operators, the same restart rule adapts to two classes of exact data.
When the initial residual energy at small singular values follows
a power law with exponent $q>2$, adaptive restart matches the
$\Theta(\eps^{-2/q})$ cost of preset doubling without knowing $q$.
For nonzero finite singular expansions, it keeps the period bounded
and requires only $\Theta(\log(1/\eps))$ exact solves.
No nondecreasing schedule chosen independently of the data and
tolerance matches both rates for the same operator and endpoint test.

\clearpage
\appendix

\section{APG iteration and evaluation counts}\label{app:apg}
This appendix proves Lemma~\ref{lem:distance-apg}, gives the convergence and cost
of the fixed-anchor benchmark in Section~\ref{sec:fixed}, and details the
evaluation bounds for adaptive restart in Corollary~\ref{cor:restart-apg}.

\subsection{One subproblem}\label{app:one-solve}
Fix $w=(x,y)$ and write $h(u)=h(u; w)$ and
$\Phi(u)=p(u)+h(u)$. Let $u^*$ minimize $\Phi$. Under
Assumption~\ref{ass:local-bounds}, the following accelerated
proximal gradient (APG) iteration implements
$\operatorname{Solve}(w,e,\xi)$ for $e>0$. Initialize $u_0=\xi\in X$.
Each block starts with $v_1=u_0$ and $t_1=1$. For
$j=1,\ldots,m_A$, where $m_A=\lceil4\sqrt{\tau L}\rceil$, set
\begin{equation}\label{apg-step}
 \begin{aligned}
 y_j&=P_C(y+\beta g(v_j)),\\
 u_j&=\prox_{p/L}\!\left(v_j-\frac{1}{L}
 \left[\nabla f(v_j)+Jg(v_j)^*y_j+\frac{v_j-x}{\tau}\right]\right).
 \end{aligned}
\end{equation}
The term in brackets is $\nabla h(v_j)$. For $j<m_A$, set
\[
 t_{j+1}=\frac{1+\sqrt{1+4t_j^2}}2,\qquad
 v_{j+1}=u_j+\frac{t_j-1}{t_{j+1}}(u_j-u_{j-1}).
\]
At the end of the block, set $u=u_{m_A}$ and compute
\[
 u^+=\prox_{p/L}\bigl(u-L^{-1}\nabla h(u)\bigr),\qquad
 r_x=L(u-u^+)+\nabla h(u^+)-\nabla h(u).
\]
If $\sqrt\tau\|r_x\|\le e$ as in \eqref{inner-accuracy}, return $\widehat x=u^+$,
$\widehat y=P_C(y+\beta g(u^+))$, and $r_x$. Otherwise, start
the next block at $u_0=u$.

\begin{proof}[Proof of Lemma~\ref{lem:distance-apg}]
The objective estimate of
Beck and Teboulle~\cite[Theorem~4.4]{BeckTeboulle2009} applies here with a local Lipschitz bound.
To see this, consider a block or test step
$z=\prox_{p/L}(v-L^{-1}\nabla h(v))$. Proximal optimality gives
$L(v-z)-\nabla h(v)\in\partial p(z)$. Combining the subgradient
inequality for $p$ with convexity of $h$ and the quadratic upper
bound for $h(z)$ at $v$ gives, for every $q\in X$,
\begin{equation}\label{app:apg-step-bound}
 2\bigl(\Phi(z)-\Phi(q)\bigr)
 \le L\bigl(\|v-q\|^2-\|z-q\|^2\bigr).
\end{equation}
The upper bound uses the Lipschitz condition only on the segment
from $v$ to $z$.

Write $\Delta_j=\Phi(u_j)-\Phi(u^*)$ for $j\ge0$. Set
$s_0=u_0-u^*$, $t_0=0$, and
$s_j=t_j u_j-(t_j-1)u_{j-1}-u^*$ for $j\ge1$.
Apply \eqref{app:apg-step-bound} at $(v_j,u_j)$ with
$q=u_{j-1}$ and $q=u^*$. Multiplying the two bounds by
$t_j(t_j-1)$ and $t_j$, respectively, and adding gives
\[
 2t_j^2\Delta_j+L\|s_j\|^2
 \le 2t_{j-1}^2\Delta_{j-1}+L\|s_{j-1}\|^2 ,
\]
since $t_j(t_j-1)=t_{j-1}^2$ and
$t_jv_j-(t_j-1)u_{j-1}-u^*=s_{j-1}$.
Summing over the block and using $t_j\ge(j+1)/2$ and
the $1/\tau$-strong convexity of $\Phi$ gives
\[
 \frac{\|u-u^*\|^2}{2\tau}\le\Delta_{m_A}
 \le\frac{2L\|u_0-u^*\|^2}{(m_A+1)^2}.
\]
The choice $m_A\ge4\sqrt{\tau L}$ therefore gives
$\|u-u^*\|\le\|u_0-u^*\|/2$. After $b$ blocks,
$\|u-u^*\|\le2^{-b}d$ with $d=\|\xi-u^*\|$.

For the test step, proximal optimality gives
$r_x\in\partial\Phi(u^+)$. Taking $(v,z,q)=(u,u^+,u^*)$ in
\eqref{app:apg-step-bound} yields
$\|u^+-u^*\|\le\|u-u^*\|$. The Lipschitz bound on
$\nabla h$ and the triangle inequality now give
\[
 \|r_x\|\le 2L\|u-u^+\|
 \le4L\|u-u^*\|\le4L\,2^{-b}d .
\]
Thus $1+\lceil\log^+(4\sqrt\tau Ld/e)/\log 2\rceil$ blocks
suffice, where $\log^+t=\log\max\{1,t\}$. A block and its test
use $m_A+2$ gradient evaluations and $m_A+1$ proximal evaluations.
Since $\tau L\ge1$, the total cost of each type is
$O(\sqrt{\tau L}[1+\log^+(4\sqrt\tau Ld/e)])$, as in Lemma~\ref{lem:distance-apg}.
\end{proof}

\subsection{The fixed-anchor benchmark}\label{app:fixed-apg}
Keep $a=w^0=a_0=(x^0,y^0)\in X\times C$ fixed in \eqref{alg:base}.
Start each solve at $\xi=x^0$ and stop if $U(w^k,e_k)\le\eps$,
starting with $k=0$. As in Section~\ref{sec:fixed}, take $\eta>0$,
$c_\omega=\max\{1,\omega\}$, $\delta_k=1/(1+\log(k+1))$, and
$e_k=\eta(\delta_k-\delta_{k+1})/[c_\omega(k+1)]$.
By \eqref{weighted-global}, the inexact iterates approach their exact counterparts.
The rate at which $e_k$ decreases also enters the APG cost
estimate \eqref{distance-apg-count}.

\begin{proposition}\label{prop:fixed-apg}
If the iteration continues without stopping, $w^k$ and
$\widehat w^k$ converge in norm to the KKT pair nearest to $a$
in the $\cM$-norm. Under Assumption~\ref{ass:local-bounds}, APG attains \eqref{output-accuracy} in
$O(\sqrt\kappa\,\eps^{-1}[1+\log(\kappa/\eps)])$ gradient and
proximal evaluations for $0<\eps<1$.
\end{proposition}
\begin{proof}
For $b^0=a$ and $(k+2)b^{k+1}=a+(k+1)Qb^k$,
Wittmann's theorem~\cite{Wittmann1992}
gives strong convergence to the nearest fixed point $w^*$ of
$Q$. Indeed, $Q$ is nonexpansive, and the weights $1/(k+2)$
decrease to zero with divergent sum and finite total variation.
By \eqref{weighted-global}, $\|w^k-b^k\|_{\cM}\le\eta/(k+1)$, so $w^k\to w^*$.
The outputs have the same limit since
$\|\widehat w^k-w^k\|_{\cM}\le U(w^k,e_k)\to0$ by \eqref{base-computable-rate}.

For the evaluation count, nonexpansiveness of $Q$ gives
$\|b^k-w^*\|_{\cM}\le D_0$ by induction. By \eqref{weighted-global},
$\|w^k-w^*\|_{\cM}\le D_0+\eta$. Since each solve starts
at $x^0$, nonexpansiveness of $T$ gives
\[
 d_k=\|x^0-(Tw^k)_x\|\le\sqrt\tau(2D_0+\eta).
\]
Using $\log((k+2)/(k+1))\ge1/(k+2)$ in the formula for $e_k$ yields
\[
 e_k\ge\frac{\eta}{c_\omega(k+1)(k+2)[1+\log(k+2)]^2}.
\]
Substitution in \eqref{distance-apg-count} bounds the cost per solve by
$O(\sqrt\kappa[1+\log\kappa+\log(k+2)])$ gradient and
proximal evaluations. By \eqref{base-computable-rate}, at most
$\lceil(2D_0/\omega+\eta)/\eps\rceil$ solves suffice.
Summing the costs gives the stated bound.
\end{proof}

\subsection{Total cost with adaptive restart}\label{app:restart-apg}
\begin{proof}[Details for Corollary~\ref{cor:restart-apg}]
For the initial solve, $\xi_0=a_{0,x}$ gives
$\|\xi_0-(Ta_0)_x\|\le\sqrt\tau\,\cR_T(a_0)\le\sqrt\tau\,U_0$.
By \eqref{distance-apg-count}, this solve costs
$O(\sqrt\kappa[1+\log^+(4\kappa U_0/e_0)])$ evaluations,
independently of $\eps$.

At stage $s$, $\|\xi_s-a_{s,x}\|\le\sqrt\tau\,U_s$.
Indeed, $\xi_s=a_{s,x}$ unless $\omega>1$ and $s\ge1$, in which
case the bound follows from $U_{\rm end}\le U_s$ at the previous
restart. In the notation of Theorem~\ref{thm:adaptive-total}, the accepted period
$\ell_s$ of the run without stopping satisfies
$P_s=\ell_sU_s\le B$ for a constant $B$ independent of $s$
and $\eps$. The same proof gives
$\|z^j-a_s\|_{\cM}\le\theta U_s+\omega P_s/2$ throughout every
trial, including retries. Nonexpansiveness of $T$ and
$\cR_T(a_s)\le U_s$ therefore imply
\[
 \|\xi_s-(Tz^j)_x\|\le\sqrt\tau\bigl(2U_s+\|z^j-a_s\|_{\cM}\bigr)
 \le\sqrt\tau\bigl[(2+\theta)U_s+\omega B/2\bigr].
\]
Every trial starts with $U_s>\eps$. Since
$H_\ell(j+1)\le\ell^2\le\ell_s^2\le B^2/U_s^2$ for $0\le j<\ell$,
\eqref{adaptive-budget} yields
\[
 e_{s,j}\ge\frac{2\theta U_s^3}{c_\omega B^2}
 >\frac{2\theta\eps^3}{c_\omega B^2},\qquad
 e_s^{\rm end}=\chi U_s>\chi\eps .
\]
Thus \eqref{distance-apg-count} bounds the cost of each solve by
$O(\sqrt\kappa[1+\log(\kappa/\eps)])$ gradient and proximal
evaluations. Summing over all solves, including failed trials
and endpoint checks, and applying \eqref{adaptive-subproblems} gives the worst-case
bound. When only $\eps$ varies, \eqref{restart-little-o} gives a total of
$o(\eps^{-1}\log(1/\eps))$ evaluations.
\end{proof}

\section{Averaging, inner accuracy, and restart periods}\label{app:averaging}
The first two subsections give the estimates for Theorem~\ref{thm:direction}
and the proof of Proposition~\ref{prop:matched-work}. Two tests of the restarted Halpern
method (RH) separate the choice of period from the effect of
resetting the anchor. Appendix~\ref{app:recovery} proves the
reconstruction error estimates used in Theorem~\ref{thm:rh} and
Remark~\ref{rem:equal}.

\subsection{Estimates for the quadratic model}\label{app:quadratic}
For a relaxation parameter $\zeta$, write the matrix acting on
differences on plane $i$ in \eqref{block} as
$Q_i(\zeta)=I-\zeta(I-T_i)$, so that $Q_i=Q_i(\omega)$.
For each plane with $d_i\ne0$, define
\[
 W_i=\begin{pmatrix}1&\alpha/(2\nu_i)\\\alpha/(2\nu_i)&1\end{pmatrix}.
\]
Since $G_i^{\mathsf T}W_i+W_iG_i=\alpha W_i$ and
$G_i^{\mathsf T}W_iG_i=\nu_i^2W_i$, expanding
$Q_i(\zeta)=(I+(1-\zeta)G_i)(I+G_i)^{-1}$ gives
\[
 Q_i(\zeta)^{\mathsf T}W_iQ_i(\zeta)=
 \left(1-\frac{\zeta[\alpha+(2-\zeta)\nu_i^2]}{1+\alpha+\nu_i^2}\right)W_i .
\]
Under the assumptions of Theorem~\ref{thm:direction}, the eigenvalues of $W_i$
lie in $[1-\alpha_*/2,1+\alpha_*/2]$. For
$\omega/2\le\zeta\le\omega<2$ and $\nu_i\le C$, the squared
contraction factor is at most $1-c(\alpha+\nu_i^2)$ for some
$c>0$. Iteration in the $W_i$-norm and uniform equivalence of
the two norms give
\[
 \|Q_i(\zeta_{k-1})\cdots Q_i(\zeta_0)\|
 \le C_1\exp[-c_1 k(\alpha+\nu_i^2)]
\]
with uniform positive constants. For the lower bound, let
$u=T_i v$. Expanding $v=u+G_i u$ gives
\[
 \|v\|^2-\|Q_i(\zeta)v\|^2
 =2\zeta\alpha u_1^2+\zeta(2-\zeta)\|G_i u\|^2 .
\]
For $\nu_i\le K\nu$, this loss is at most
$C_2(\alpha+\nu^2)\|v\|^2$ since $\|T_i\|\le1$ and
$\|G_i\|=O(\nu)$. These estimates apply both to $\zeta_j=\omega$
and to $\zeta_j=\omega(j+1)/(j+2)$. The second choice removes
the anchor term $(a-w^j)/(j+2)$ from the Halpern update.
Both unanchored iterations therefore have the ordinary step
count $\Theta((\alpha+\nu^2)^{-1})$ in Theorem~\ref{thm:direction}.

For $\zeta=\omega$, the eigenvalues of $Q_i$ are
$1-\omega+\omega/(1+\lambda)$, where
$\lambda=(\alpha\pm\mathrm i\sqrt{4\nu_i^2-\alpha^2})/2$.
On each plane with $d_i\ne0$ and $\nu_i\le K\nu$, the real
parts tend to one and the imaginary parts have magnitude
$\Theta(\nu)$. In coordinates scaled by $W_i^{1/2}$, each step
rotates the error through an angle of order $\nu$ and reduces
its length by a fraction of order $\alpha+\nu^2$.
For Figure~\ref{fig:rotation}, the KKT pair is zero and only $(x_2,y_2)$
changes. With $\varphi=\arctan h$ and $\gamma=0$, \eqref{block} gives
\[
 Q_2=T_2=\frac{1}{1+h^2}\begin{pmatrix}1&-h\\h&1\end{pmatrix}
 =\cos\varphi\begin{pmatrix}\cos\varphi&-\sin\varphi\\
                   \sin\varphi&\cos\varphi\end{pmatrix}.
\]
Identify the error $(x_2,y_2)$ with $x_2+\mathrm i y_2$.
Then $T_2$ multiplies it by $z=\cos\varphi\,e^{\mathrm i\varphi}$,
and $I-T_2$ multiplies it by
$1-z=\sin\varphi\,e^{\mathrm i(\varphi-\pi/2)}$.
Thus the residual vector is a scaled rotation of the error.
Their relative norms agree on this plane.
In Figure~\ref{fig:rotation}(a), the horizontal axis points along $d_2$ and
all residual vectors are divided by $\|d_2\|$. By \eqref{mean},
the two relative residual norms in Figure~\ref{fig:rotation}(b) are
\[
 |z|^k,\qquad |g_k(z)|=\frac{|1-z^{k+1}|}{(k+1)|1-z|}.
\]
At $\varphi=\pi/12$, these quantities first fall below $1/2$
at $k=20$ and $k=12$, respectively. At $k=12$,
$\sum_{j=0}^{12}|z|^j/13\approx0.819$ while
$|\sum_{j=0}^{12}z^j|/13\approx0.483$.

The two-variable test in Section~\ref{sec:geom} also describes the free
variables of a linear program and its quadratic extension.
For $0<h<1$, $\gamma\ge0$, and $\bar x=(1,1,0)^{\mathsf T}$,
consider
\[
 \min_{x\ge0}\ x_3+\tfrac{\gamma}{2}\|x-\bar x\|^2
 \quad\text{subject to}\quad x_1+x_3=1,\quad h x_2+x_3=h .
\]
The pair $(\bar x,0)$ satisfies the KKT conditions. Set
$\tau=\beta=\omega=1$ and $y^0=0$, and perturb either $\bar x_1$
or $\bar x_2$ by $0.1$. Nonexpansiveness and convex averaging
keep all centers and exact outputs within $0.1$ of $(\bar x,0)$,
so the first two primal variables remain positive. If $x_3=0$
at the center, the derivative of the smooth part of the
subproblem with respect to the third
coordinate at the output is
$1+\widehat y_1+\widehat y_2+(1+\gamma)\widehat x_3
\ge1-\sqrt2/10>0$. Optimality forces $\widehat x_3=0$, so
both updates preserve $x_3=0$. The free coordinates
$(x_1-1,x_2-1)$ follow exactly the iteration with
$A=\operatorname{diag}(1,h)$ and $b=0$.

Figure~\ref{fig:work} (left) uses $1/h=2+\sqrt3,8,16,32,64,100$.
The first point for $\gamma=0$ and the $x_2$ start is the
experiment in Figure~\ref{fig:rotation}. To isolate the effect of direction, compare $x^0=(0.1,0)^{\mathsf T}$
and $x^0=(0,0.1)^{\mathsf T}$ at the same $h$ and $\gamma$.
The first start confines the residual to the plane with singular
value one. Its evolution is independent of $h$ for fixed $\gamma$.
The second confines it to the plane with singular value $h$.
Varying $\gamma$ at fixed $h$ on this plane isolates the effect
of curvature. Here \eqref{eq:step-ratio} applies with $\alpha=\gamma$,
$\nu=h$, and $\alpha_*=1$. As $h\downarrow0$, the predicted
ratios are of order $h^{-1}$ for $\gamma=0$ or $h^2$,
$h^{-1/2}$ for $\gamma=h^{3/2}$, and one for $\gamma=h$.
At $h=0.01$, the corresponding step counts
$(k_{\rm P},k_{\rm H})$ are $(13\,864,376)$, $(6\,949,374)$,
$(1\,273,353)$, and $(95,187)$. Higher curvature reduces both
counts, with a larger reduction for ordinary iteration.

The figure tests after every step. For comparison, at $h=0.01$
we also test at lengths $4,8,16,\ldots$ from the same anchor.
For the $x_2$ start the two methods then use $(32\,777,1\,028)$
solves at $\gamma=0$ and $(258,515)$ at $\gamma=h$, including
all trials and endpoint checks but excluding initialization.
For the $x_1$ start, both pass the first check in five solves
at all four curvatures.

The orders in Theorem~\ref{thm:direction} extend to one stage with inexact
solves. Retain the hypotheses of the theorem with $U=U_s$,
start at length four, and use \eqref{adaptive-budget} with $\eps\le\rho U_s$ and
$2\theta+2\chi<\rho$. Strengthen \eqref{share} by replacing its right
side with $(\rho+2\theta+\delta)U_s$. For each update, let
$b^\ell$ be its exact endpoint. Nonexpansiveness bounds the
distance to $b^\ell$ by $\omega\sum_{j<\ell}e_{s,j}\le2\theta U_s$.
Since $I-T$ is nonexpansive and $e_s^{\rm end}=\chi U_s$,
\[
 -2\theta U_s\le U_{\rm end}-\cR_T(b^\ell)
 \le(2\theta+2\chi)U_s .
\]
Acceptance requires $\cR_T(b^\ell)\le(\rho+2\theta)U_s$ and
is guaranteed if $\cR_T(b^\ell)\le(\rho-2\theta-2\chi)U_s$.
The lower and upper bounds in the proof of Theorem~\ref{thm:direction} apply
at these two targets. Doubling preserves both orders since the
total cost lies between the accepted length and four times
that length.

\subsection{APG cost for the family of nonlinear programs}\label{app:nonlinear}
\begin{proof}[Proof of Proposition~\ref{prop:matched-work}]
Take $0<a\le1/32$, $\eps=ad/8$, and write $v=w-w^*=(x,\zeta)$,
$w^*=(0,2)$, and $D(w)=\|v\|$. For $D(w)\le1$, the box
is inactive and $y>0$, so
\[
 \cA(w)=a(\zeta,-x)+a^2((3+\zeta)x,-x^2/2).
\]
The first term is orthogonal to $v$. The second has norm at most
$5a^2D(w)$ and inner product $a^2(3+\zeta/2)x^2$ with $v$.
Hence $aD(w)/2\le\|\cA(w)\|\le3aD(w)/2$.
For $q=Tw-w^*$, $D(Tw)\le D(w)$ and $v=q+\cA(Tw)$.
Squaring gives
$(1+a^2/4)D(Tw)^2\le D(w)^2\le(1+10a^2)D(Tw)^2$.
In complex coordinates, $v=(1-\mathrm i a)q+O(a^2|q|)$.
Thus the angle from $v$ to $q\ne0$ is $a+O(a^2)$.

Projection keeps the APG iterates in $[-2,2]$, so every
extrapolation lies in $[-6,6]$. On this interval $y+g_a(u)>0$ and
\[
 1\le h''(u; w)=1+a^2(2+y+3au+3a^2u^2/2)\le L=1+18a^2 .
\]
Lemma~\ref{lem:distance-apg} applies at $a_0=(d,2)$. Since
$\cR_T(a_0)=\|\cA(Ta_0)\|$, \eqref{restart-upper-properties} gives
$\eps<ad/(2\sqrt{1+10a^2})\le U_0\le2ad=16\eps$.
Suppose all previous solves met \eqref{inner-accuracy}. By nonexpansiveness
and \eqref{adaptive-budget}, either update accumulates at most
$\sum_{j<\ell}e_{s,j}=2\theta U_s$ in one trial.
Failed trials leave the anchor unchanged. The endpoint solve
adds at most $\chi U_s$ to the output error and does not affect
the next anchor. Summing over $U_s=\rho^sU_0$ gives
$D(w)\le d+[2\theta/(1-\rho)+\chi]U_0\le d+9\eps<1$
at the next center. Lemma~\ref{lem:distance-apg} then ensures \eqref{inner-accuracy}, completing
the induction.

For Halpern steps, $U_0\le16\eps$ permits at most four stages.
Since $D(a_s)=O(d)$ and $U_s>\eps=ad/8$, \eqref{acceptance-estimate} and doubling
give $\ell=O(a^{-1})$ and $O(a^{-1})$ solves including retries.
By $H_\ell(j+1)\le\ell^2$, all tolerances in \eqref{adaptive-budget} are
$\Omega(a^3d)$, as is $e_0$. The projected gradient map
contracts on $[-6,6]$ with factor at most $\lambda=1-1/L=O(a^2)$.
Each solve starts at $u_0=a_{s,x}$. For $u^*=(Tw)_x$,
set $\Delta_j=|u_j-u^*|$. Then $\Delta_0=O(d)$.
The first extrapolation weight is zero and the rest lie in
$[0,1)$, so
\[
 \Delta_1\le\lambda \Delta_0,\qquad \Delta_2\le\lambda \Delta_1,\qquad
 \Delta_{j+1}\le\lambda(2\Delta_j+\Delta_{j-1})\quad(j\ge2).
\]
Thus $m_A=\lceil4\sqrt L\rceil=5$ and $\Delta_5=O(\lambda^3d)=O(a^6d)$.
By \eqref{apg-test-bound}, $\|r_x\|\le4L\Delta_5=o(a^3d)$. For small $a$ one block
suffices per solve, giving $O(a^{-1})$ evaluations of each type.

For ordinary steps, firm nonexpansiveness gives
$\sum_{j\ge0}\cR_T(T^j a_s)^2\le D(a_s)^2$ by telescoping.
Thus $\cR_T(T^\ell a_s)\to0$. As in Appendix~\ref{app:quadratic},
$U_{\rm end}\le\cR_T(T^\ell a_s)+(2\theta+2\chi)U_s$.
Since $2\theta+2\chi=3/8<\rho$, each stage ends in finitely
many trials. Count only updates in trials that set a new anchor
or terminate the algorithm. Let $n$ be this count plus one for the
final solve. By nonexpansiveness, the output differs from $T^n a_0$
by at most $2\theta\sum_s U_s+\chi U_0\le9\eps$.
For $n\le1/(20a^2)$, its distance from $w^*$ is at least
$(1+10a^2)^{-n/2}d-9\eps\ge(1-5na^2)d-9\eps>d/2$.
Its KKT residual would exceed $ad/4=2\eps$, contradicting
the stopping test. Each solve uses at least one evaluation
of each type, giving the lower bound $\Omega(a^{-2})$.
\end{proof}

In Figure~\ref{fig:work} (right), each solve took five APG steps and
one test, hence seven gradient and six proximal evaluations.
At $a=1/2048$, including initialization, retries, and endpoint
checks, RH and ordinary steps used $32\,779$ and $8\,388\,627$
solves, or $229\,453$ and $58\,720\,389$ gradient evaluations,
respectively.

\subsection{Fixed and adaptive periods for a planar rotation}\label{app:rotation}
To isolate the effect of the restart period, consider pure
rotation at $\omega=2$. Take
$Ax=0$, $A=\operatorname{diag}(\nu,1)$,
zero objective, $\tau=\beta=1$,
$x^0=(1,0)^{\mathsf T}$, and $y^0=0$. Only the first singular
plane contributes. An ordinary step rotates the error through
$2\varphi$, where $t=\sin\varphi=\nu/\sqrt{1+\nu^2}$.
The initial residual is $U=t$. By the geometric sum in \eqref{mean},
the exact residual after $\ell$ Halpern steps divided by $U$ is
\[
 b_\ell(t)=\frac{|\sin((\ell+1)\varphi)|}{(\ell+1)t}.
\]

All runs target a single halving, with $\rho=1/2$,
$\theta=1/8$, and $\chi=1/16$. For this comparison alone,
the endpoint test adds $\chi U$ even for exact updates.
The exact mode of Algorithm~\ref{alg:restart} sets $\chi=0$.
With a fixed period $\ell$,
each cycle resets the anchor. After $n$ exact cycles the bound
is $(b_\ell(t)^n+\chi)U$. The cost is
$(\ell+1)\lceil\log(\rho-\chi)/\log b_\ell(t)\rceil=\Theta(t^{-2})$
for fixed $\ell\ge1$ as $t\downarrow0$, since
$b_\ell(t)=1-\ell(\ell+2)t^2/6+O_\ell(t^4)$. If $t$ is known,
$\ell=\lceil1/((\rho-\chi)t)\rceil-1$ suffices for one exact cycle.

Adaptive trials start at length four and double after failure,
always from the original anchor. By \eqref{weighted-global} and \eqref{adaptive-budget}, inexact
solves confined to the first plane perturb the center by at
most $\theta U$. On this plane $I-T$ scales lengths by $t$, so
\[
 b_\ell(t)-t\theta\le U_{\rm end}/U\le b_\ell(t)+t\theta+2\chi .
\]
As $t\downarrow0$, $b_\ell(t)\to1$ if $\ell t\to0$, whereas
$b_\ell(t)\le1/((\ell+1)t)$. Thus the first successful length
and the total number of solves are both $\Theta(1/t)$.
At $\varphi=\pi/12$ the lower bound exceeds $0.714$ at length
four and the upper bound is below $0.462$ at length eight.

\begin{figure}[tbp]
\centering
\includegraphics[width=.84\linewidth]{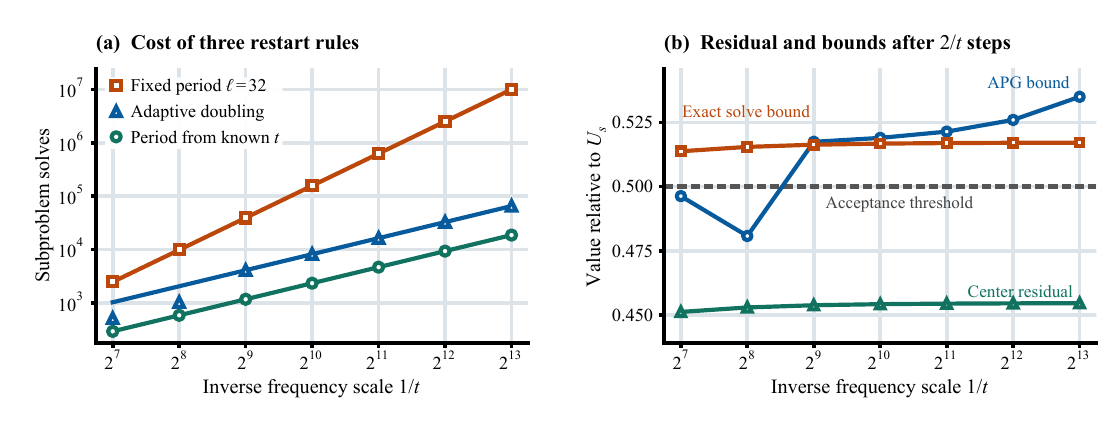}
\caption{Effect of the period on the first residual halving.
(a) Solve counts for exact steps (lines) and APG (markers).
(b) At $\ell=2/t$ all seven center residuals meet the target.
With the common endpoint allowance, the bound passes twice
with APG and never with exact solves.}\label{fig:period}
\end{figure}

Figure~\ref{fig:period} compares period 32, adaptive doubling,
and the period chosen from $t=2^{-m}$, $m=7,\ldots,13$.
Each trial costs $\ell+1$ solves, excluding initialization.
APG uses $L=2$. A fixed cycle starts all solves from the
previous cycle's primal output, initially $x^0$. A failed
adaptive trial leaves the starting point unchanged.
The fitted exponents against $1/t$ are $1.999$, $0.999$, and
$1.000$ for exact solves and $1.996$, $1.177$, and $1.000$
for APG, respectively. At $\ell=2/t$, the exact center ratios
lie between $0.451$ and $0.455$. Adding $\chi$ puts all seven
above $1/2$. Near this threshold, a small change in the
computed bound can trigger another doubling.

\subsection{Resetting the anchor in a nonlinear problem}\label{app:reset}
The next comparison fixes the trial lengths to isolate the
effect of updating the anchor and resetting the Halpern index.
For \eqref{scalar}, take $a=1/32$, $d=1/4$, $a_0=(d,2)$, and
$\eps=2^{-22}$. The other parameters are those of Section~\ref{sec:rate-tests}.
To avoid subtracting nearly equal numbers, store $\zeta=y-2$
and evaluate the shifted multiplier and inner gradient at $u$ by
\[
 \zeta_+=\max\{-2,\zeta+au(1+au/2)\},\qquad
 \nabla h(u; w)=u-x+a[\zeta_++au(3+\zeta_+)].
\]
Each block uses five APG steps and two additional gradient
evaluations for the test. The comparison run uses the trial
lengths, inner starts, tolerances, and acceptance decisions
recorded by RH. It keeps the original anchor and continues
the index across accepted trials. RH rejects lengths four
through 64 and then keeps period 128. After $1807$ solves
($12\,649$ gradient evaluations), the bound is $1.80\times10^{-7}$
with resets and $1.51\times10^{-4}$ without them.

\begin{figure}[tbp]
\centering
\includegraphics[width=.84\linewidth]{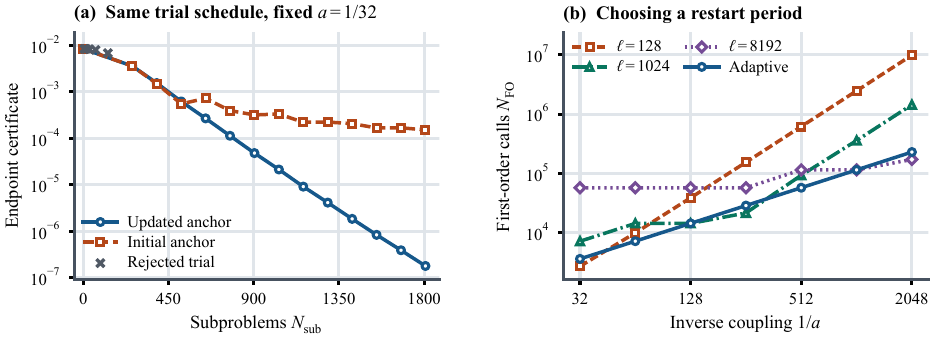}
\caption{Nonlinear inequality. (a) The two runs have the same trial
schedule. Crosses mark rejected trials. (b) Costs of adaptive restart
and three fixed periods as the coupling $a$ decreases.}\label{fig:replay}
\end{figure}

A separate test uses the seven problems in Figure~\ref{fig:work} (right).
For each fixed period $2^j$, $2\le j\le13$,
the endpoint bound sets the next cycle's error budget. RH
selects the best tested period $4/a$ in all seven cases.
Including failed trials, RH uses about $33\%$ more gradient
evaluations than this choice. At $a=1/2048$, periods 128 and
8192 require $9\,886\,051$ and $172\,060$ gradient evaluations,
respectively. RH uses $229\,453$ (Figure~\ref{fig:replay}).

\subsection{Reconstruction error for compact inverse problems}\label{app:recovery}
For Theorem~\ref{thm:rh}, fix the periods and restart decisions of the
run with noisy data and apply them also to the exact data.
On plane $j$, represent the pair by $z_j=x_j+\mathrm i y_j$.
The proximal map sends $z_j$ to $r_j(z_j-\mathrm i b_j^\delta)$
and has scalar fixed point $b_j^\delta/\sigma_j$. This
coordinatewise identity holds even if $Ax=b^\delta$ is
inconsistent. At stage $s$, let $\ell$ be the current trial
length and $\ell_k$ the accepted period at stage $k<s$. Set
\[
 P_j=\left(\prod_{k=0}^{s-1}g_{\ell_k}(r_j)\right)g_\ell(r_j),
 \qquad m_j=r_jP_j .
\]
Starting from zero, the center and proximal output at the
trial endpoint are
\[
 (1-P_j)b_j^\delta/\sigma_j
 \quad\text{and}\quad (1-m_j)b_j^\delta/\sigma_j .
\]
Since $r_j-1=\mathrm i\sigma_jr_j$, subtracting the output
from the center gives $\mathrm i m_j b_j^\delta$. Taking the real
part of the output gives the primal component in \eqref{noisyfilter}.
The component of the data in $\ker A^*$ contributes to the
residual but leaves the primal output unchanged.

To derive \eqref{mass}, multiply
$1+\sigma_j^{-2}=1+t^{-2}+2\int_{\sigma_j}^t u^{-3}\,du$
by $|d_j|^2$ and sum over $\sigma_j\le t$. By \eqref{tail} and $q>2$,
\[
 M(t)=(1+t^{-2})H(t)+2\int_0^t u^{-3}H(u)\,du\asymp t^{q-2}.
\]
At termination the exact-data reference output has error
coefficients $-\operatorname{Re}(m_j)x_j^*$. For
$\sigma_j>t$, each absolute error is at most $1/t$ times
the corresponding residual amplitude. The squared reference
error is therefore at most $M(t)+(\eps+\delta)^2/t^2$.
Taking $t=\eps^{2/q}$ gives error $O(\eps^{1-2/q})$.

Write $N=N_{\rm RH}$. The product $m_j$ is a convex combination
of powers $r_j^h$ with $1\le h\le N$. Since $|r_j|\le1$ and
$|1-r_j|\le\sigma_j$, telescoping gives $|1-m_j|\le N\sigma_j$.
By \eqref{noisyfilter}, perturbing the data changes the primal output by at
most $N\delta=O(\eps^{1-2/q})$. For exact data,
$\operatorname{Re}m_j\ge1/2$ when $\sigma_j\le1/(2N)$.
The squared error is then at least $M(1/(2N))/4$, which
gives the matching lower bound by \eqref{mass}.

For $2<q\le4$, a lower bound also holds uniformly over the
admissible noise. Put $\zeta=(q-2)/2\in(0,1]$. Since
$1-|r_j|^{2h}\le h\sigma_j^2$ and $|1-r_j^h|\le h\sigma_j$,
$2(1-\operatorname{Re}r_j^h)=1-|r_j|^{2h}+|1-r_j^h|^2
\le h(h+1)\sigma_j^2$. Averaging gives
$0\le1-\operatorname{Re}m_j\le N^2\sigma_j^2$.
Choose $D>1$ so large that
$M(t)-M(t/D)\ge c t^{2\zeta}$ for all sufficiently small $t$.
Consider $K$ disjoint bands $t/D<\sigma_j\le t$ with
$t=D^{-i}/(2N)$, $0\le i<K$. On each band
$\operatorname{Re}m_j\ge1/2$, so the reference error has norm
at least $c_1t^\zeta$ with $c_1$ independent of $K$.

On at least one band the noise norm is at most $\delta/\sqrt K$.
There the change in output is bounded by
\[
 N^2t\delta/\sqrt K
 =N^{1+\zeta}\delta\,(Nt)^{1-\zeta}t^\zeta/\sqrt K
 \le C t^\zeta/\sqrt K ,
\]
since $1+\zeta=q/2$, $N=O(\eps^{-2/q})$, $\delta\le\eps/\lambda$,
and $Nt\le1/2$. Choose $K$ independently of the data perturbation
and $\eps$ so that $C/\sqrt K<c_1/2$. The reverse triangle
inequality gives an error of at least $c_1t^\zeta/2$ on this
band. Since $t\asymp1/N$ for fixed $K$, this proves the lower
bound $\Omega(\eps^{1-2/q})$.

For the equal-cost comparison in Remark~\ref{rem:equal}, take exact data
and $2<q<4$. By Theorem~\ref{thm:rh} the RH error is
$\Theta(N^{-(q-2)/2})$. With a fixed anchor and no early stopping,
the error at solve $N$ has coefficients
$-\operatorname{Re}(m_j)x_j^*$, where
$m_j=r_jg_{N-1}(r_j)$. The geometric sum gives
$|m_j|\le\min\{1,2/(N\sigma_j)\}$. The squared error is at most
$M(1/N)$ on $\sigma_j\le1/N$. Each band
$2^i<N\sigma_j\le2^{i+1}$ contributes at most
$C N^{2-q}2^{i(q-4)}$, summable since $q<4$.
For $\sigma_j\le1/(2N)$, $|1-m_j|\le N\sigma_j\le1/2$.
Hence $M(1/(2N))/4$ gives the matching lower bound.

\section{Solve counts and reconstruction errors}\label{app:counts}
This appendix describes the inverse problems in Sections~\ref{sec:inverse-cost}
and~\ref{sec:period-comparison}, bounds the truncation errors, and gives the data
and stopping tests for the linear systems in Section~\ref{sec:benchmarks}.

\subsection{Inverse problems and truncation errors}\label{app:inverse}
For harmonic continuation (Figure~\ref{fig:harmonic}), the basis
$1,\sqrt2\cos(j\varphi)$, $j\ge1$, is orthonormal for
$d\varphi/(2\pi)$. At radius $1/2$ the singular values are
$\sigma_j=2^{-j}$, $j\ge0$. The boundary coefficients and data are
\[
 x_j^*=\sqrt{(1-2^{-q})(1+4^j)}\,2^{-qj/2},\qquad
 b_j=2^{-j}x_j^*.
\]
Thus $H(t)=2^{-q\lceil\log_2(1/t)\rceil}$ for $0<t\le1$.
The tests use $q=3,4,6$, 256 fractional bits, and $J=40$ terms.
The omitted contribution
to the squared residual is at most $2^{-qJ}$. At $q=6$ and
$\eps=2^{-8}$, ordinary iteration takes $50$ solves and RH
takes $71$.

For $-b''=\pi^2 x$ with zero boundary values on $(0,1)$, let
$p_j(t)=\sqrt2\sin(\pi jt)$. Then $Ap_j=j^{-2}p_j$.
For $x^*=p_1$, $|g_4((1+\mathrm i)/2)|=\sqrt{41}/20<1/2$,
so RH keeps period four. For $x^*=\bm1_{[1/4,1/2]}$,
$x_j^*=\sqrt2[\cos(\pi j/4)-\cos(\pi j/2)]/(\pi j)$.
Thus $|d_j|^2=O(j^{-6})$ with a matching lower bound for
$j\equiv1\pmod8$. Summing over $j\ge t^{-1/2}$ gives $q=5/2$.

Table~\ref{tab:heat-rates} gives the rates for the two sources
in Figure~\ref{fig:schedules}. For the sine source, the
residuals at solve $n$ are $2^{-n/2}$ for ordinary steps and
$|1-r_1^n|/n$ for a fixed anchor, where $r_1=(1+\mathrm i)/2$.
Theorem~\ref{thm:periods} gives the restart costs for this finite expansion.
For the discontinuous source, \eqref{tail} holds with $q=5/2$.
Proposition~\ref{prop:fixedinverse} gives the counts without restart and
Theorems~\ref{thm:rh} and~\ref{thm:periods} give those with restart. The first two
methods test at every solve. Both restart methods test initially
and at endpoints. Each trial costs $\ell+1$ solves, even if it fails.

\begin{table}[!htbp]
\caption{Exact proximal solves for the two heat sources as $\eps\downarrow0$.
Both columns use $b=Ax^*$, $w^0=0$, and $\tau=\beta=\omega=1$.
Here $\Lambda=\log(1/\eps)$.}\label{tab:heat-rates}
\centering\small
\begin{tabular*}{\linewidth}{@{\extracolsep{\fill}}lcc@{}}
\toprule
Update & $x^*(t)=\sqrt2\sin(\pi t)$ & $x^*=\bm1_{[1/4,1/2]}$\\
\midrule
Full proximal steps & $\Theta(\Lambda)$ & $\Theta(\eps^{-8/5})$\\
Fixed Halpern anchor & $\Theta(\eps^{-1})$ & $\Theta(\eps^{-1})$\\
Preset doubling ($4,8,16,\ldots$) & $\exp(\Theta(\sqrt{\Lambda}))$ & $\Theta(\eps^{-4/5})$\\
Adaptive restart ($\ell_{\rm init}=4$, $\rho=1/2$) & $\Theta(\Lambda)$ & $\Theta(\eps^{-4/5})$\\
\bottomrule
\end{tabular*}
\end{table}

For the discontinuous source in Table~\ref{tab:heat}, set
$r_j=(1-\mathrm i/j^2)^{-1}$ and
$c_j=2[\cos(\pi j/4)-\cos(\pi j/2)]^2$. Direction $j$
contributes $c_j/[\pi^2j^2(1+j^4)]$ to the squared initial
residual. Since $c_j\le8$ and each factor has modulus at most
one, the sum beyond $M$ is bounded by $8/(5\pi^2M^5)$.
The cutoff $M$ increases until interval bounds with 128
fractional bits decide the test. For a fixed anchor,
$|1-r_j^h|/h\ge(1-|r_j|^n)/n$ for $h\le n$ because the
averages of $1,|r_j|,\ldots$ decrease. This bound rules out
early stopping before the remaining solves are checked in order.

At equal cost $N=N_{\rm RH}$, use
$m_j=r_j\bigl(\prod_{k=0}^{s-1}g_{\ell_k}(r_j)\bigr)g_\ell(r_j)$
for restart, where $\ell$ is the terminal trial length,
and $m_j=r_jg_{N-1}(r_j)$ for the fixed anchor. Since
$\|x^*\|^2=1/4$, the squared reconstruction error is
\[
 \frac14-\sum_{j\ge1}\frac{c_j}{\pi^2j^2}
       [1-(\operatorname{Re}m_j)^2].
\]
The average exponent of $r_j$ in $m_j$ is
$B=1+(\sum_{k=0}^{s-1}\ell_k+\ell)/2$ for restart and $B=(N+1)/2$ for the
fixed anchor. Hence $1-(\operatorname{Re}m_j)^2\le2|1-m_j|
\le2B/j^2$. The omitted sum is at most $16B/(3\pi^2M^3)$
with $M=8192$ for RH and $M=16\,384$ for the fixed anchor.
Over the five budgets in Table~\ref{tab:heat}, the fitted
slopes of error against cost are $-0.251$ for the fixed anchor
and $-0.240$ for RH, close to the predicted $-1/4$.

For the sine source, $r_1^4=-1/4$ permits rational arithmetic.
For the discontinuous source at $\eps=2^{-16}$, period four
takes $5\,405\,191$ solves and the mixed schedule of Remark~\ref{rem:mixed}
takes $36\,868$. The $8199$ solves in failed RH trials account
for $88\%$ of the cost difference from preset doubling.

\begin{figure}[!htbp]
\centering
\includegraphics[width=.91\linewidth]{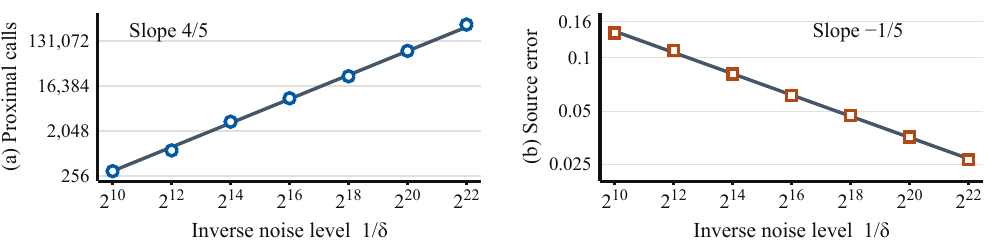}
\caption{Recovery of the discontinuous heat source from inconsistent
data with $\eps=3\delta$. The fitted slopes against $1/\delta$
are (a) $0.815$ for the total number of exact solves and
(b) $-0.200$ for the $L^2$ reconstruction error. The lines show
the slopes $4/5$ and $-1/5$ predicted by \eqref{rh-rate} for $q=5/2$.}
\label{fig:noisy}
\end{figure}

To test the stability estimate \eqref{rh-rate} for the discontinuous
source, set $\eps=3\delta$, $\delta=2^{-m}$, $m=10,12,\ldots,22$,
and $J=8\lceil\delta^{-2/5}/8\rceil$.
The three perturbations are
\[
 \delta p_1,\qquad \delta p_J,\qquad
 \frac{\sqrt6\,\delta}{\pi}\sum_{i\ge1}\frac{p_{iJ}}{i}.
\]
The second perturbation acts at $\sigma_J\asymp\delta^{4/5}$.
Figure~\ref{fig:noisy} uses the third. Since $J$ is a multiple of eight,
$x^*_{iJ}=0$. Fitting the third perturbation would require
source coefficients proportional to $i$, which are not square
summable. Across the seven noise levels, the slopes against
$1/\delta$ are $0.832$, $0.815$, and $0.815$ for cost and
$-0.207$, $-0.199$, and $-0.200$ for error, respectively.
For the third perturbation, the $L^2$ error decreases from
$0.13832$ to $0.02647$ over this range of noise levels.

For noisy data the center residual amplitude is $|m_j b_j^\delta|$.
Let $B'=1+\sum_{k=0}^{s-1}\ell_k+\ell$. As in Appendix~\ref{app:recovery},
$1-\operatorname{Re}m_j\le(B')^2/j^4$. The omitted reduction in
squared reference error is at most $16(B')^2/(5\pi^2 M^5)$.
For the third perturbation, $1-|m_j|^2\le2(1-\operatorname{Re}m_j)$.
Beyond $K$ noise terms, summing $i^{-6}$ bounds the omitted
reduction in squared noise residual and the omitted squared
change in the output, respectively, by
\[
 \frac{12\delta^2(B')^2}{5\pi^2 J^4K^5}
 \quad\text{and}\quad
 \frac{6\delta^2(B')^4}{5\pi^2 J^4K^5}.
\]
Both cutoffs increase as needed for the stopping tests. The
reported errors use 8192 source terms and 128 noise terms.
The first two perturbations change only one coefficient each.
Only the perturbation on $p_1$ contributes a cross term.
\begin{table}[!htbp]
\caption{Discontinuous heat source, $\eps=2^{-m}$. The first four rows
count exact solves to meet the residual tolerance. The last two give
$L^2$ errors at the same budget $N=N_{\rm RH}(\eps)$, with early
stopping disabled for the fixed anchor.}\label{tab:heat}
\centering\small
\begin{tabular*}{\linewidth}{@{\extracolsep{\fill}}lrrrrr@{}}
\toprule
$m$ & 8 & 10 & 12 & 14 & 16\\
\midrule
Full steps & 777 & $4\,031$ & $53\,508$ & $474\,575$ & $4\,324\,151$\\
Fixed anchor & 154 & 506 & $2\,167$ & $8\,578$ & $33\,295$\\
Preset doubling & 259 & 516 & $2\,054$ & $4\,103$ & $16\,393$\\
Adaptive restart & 255 & 578 & $2\,118$ & $7\,242$ & $25\,678$\\
\midrule
Fixed anchor error at $N$ & 0.12245 & 0.10014 & 0.07208 & 0.05293 & 0.03864\\
Adaptive error at $N$ & 0.14755 & 0.11249 & 0.08504 & 0.06549 & 0.04695\\
\bottomrule
\end{tabular*}
\end{table}

\subsection{Discrete systems and network loads}\label{app:networks}
For the two linear systems in Section~\ref{sec:benchmarks}, the data files
use \texttt{Step} for the Restarted relaxed ALM and
\texttt{Plain} for the Plain ALM. The former takes
$z^{j+1}=z^j+\omega(j+1)(\widehat z^j-z^j)/(j+2)$ and, like
RH, tests $U$ at initialization and at trial endpoints.
The latter takes full steps and tests $U$ after every solve.

For the heat problem, extend both discrete variables by zero
after the first $N$ sine coefficients. Only the feasibility
residual acquires a tail. With $J=65\,536$ and $b_j=x_j^*/j^2$,
set $\delta_N^2=\sum_{j=N+1}^J |b_j|^2+8/(5\pi^2J^5)$.
Orthogonality gives a full residual of at most $2\delta_N$
for a discrete tolerance of $\sqrt3\delta_N$. At $N=64$, RH,
the Restarted relaxed ALM, and the Plain ALM use $1\,079\,288$,
$595\,841\,200$, and $61\,008\,152$ operator pairs, respectively.
For RH the full residual is below $8.35\times10^{-6}$ and the
source error is $0.0580$. With a fixed full tolerance $10^{-3}$
and discrete tolerance $\sqrt{10^{-6}-\delta_N^2}$, RH uses
$17\,240$ pairs at each $N=16,24,32,48,64$.

On the $n$-rung ladder, the eigenvalues of $AA^{\mathsf T}$
are $[4\sin^2(\pi j/(2n))+2h]/6$ for $0\le j<n$ and $h=0,1$.
For each $n=8,16,32,64,128$, NumPy's default generator draws a
$2\times n$ array of uniform weights on $[0.5,1.5]$ for each
seed in $\{7121,7127,7129,7151,7159,7177\}$. Through loads have
unit supply in the first quarter and unit demand in the last,
distributed in proportion to the weights. Local loads use the
first row on one rail and its negative on the other. Each load
is then scaled to unit norm. Local loads are orthogonal to all
directions symmetric across the rails, including those with
the smallest positive singular values. At $n=128$ and
$\gamma=10^{-4}$, the median costs for RH, the Restarted relaxed
ALM, and the Plain ALM are $92\,376$, $2\,527\,360$, and $815\,556$ pairs for through
loads and $552$, $624$, and $464$ for local loads.

\begin{figure}[tbp]
\centering
\includegraphics[width=.98\linewidth]{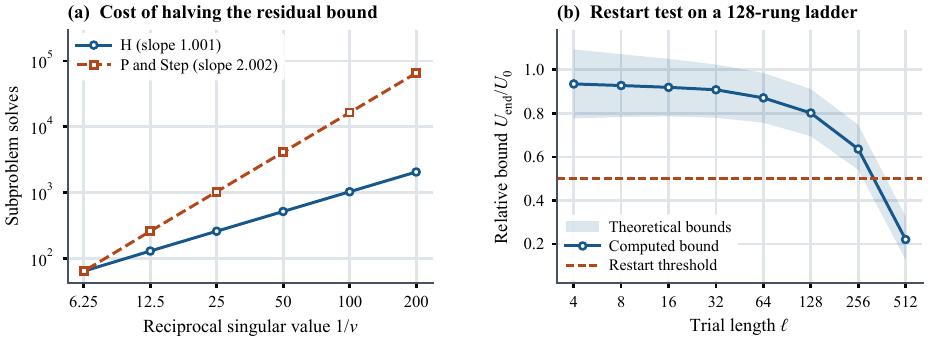}
\caption{One stage on the ladder. (a) Median solve counts over
six loads with $\gamma=\nu^2$. H denotes RH. P takes full steps
and Step removes only the anchor term. All three use the same
trial test. P and Step have identical counts. (b) The shaded
interval bounds the effect of inner errors on $U_{\rm end}/U_0$.
The first successful trial has length 512.}
\label{fig:network}
\end{figure}

Figure~\ref{fig:network}(a) tests one residual halving for
through loads, adding $n=256$ and setting $\gamma=\nu^2$,
where $\nu=2\sin(\pi/(2n))/\sqrt6$. The norm of the initial
residual component for $\nu$, divided by $U_0$, ranges from
$0.7655$ to $0.8097$. This exceeds $\rho+2\theta+0.015=0.765$,
as required in Appendix~\ref{app:quadratic}. The fitted exponents
against $1/\nu$ are $1.001$ for RH and $2.002$ for either
unanchored update. At $n=256$ the counts are $2053$ and
$65\,546$ solves, respectively, including failed trials and
endpoint checks but excluding initialization.

Panel (b) fixes $n=128$, seed 7121, and $\gamma=10^{-4}$.
For $\omega=1$, \eqref{weighted-global} and \eqref{adaptive-budget} give the sharper estimate
\[
 -\Delta_\ell\le
 \frac{U_{\rm end}-\cR_T(b^\ell)}{U_0}
 \le\Delta_\ell+2\chi,\qquad
 \Delta_\ell=\frac{2\theta\ell}{(\ell+1)H_\ell},
\]
where $b^\ell$ is the exact Halpern endpoint. The ratio
$U_{\rm end}/U_0$ exceeds $0.5403$ at length 256 and is below
$0.3258$ at length 512. Thus the former fails the halving test
and the latter passes.

For these linear systems, one APG block and its test cost
$\lceil4\sqrt{2+\gamma}\rceil+2$ operator pairs. The Plain ALM
starts each solve at the current primal center. The method of
Chambolle and Pock uses step sizes $0.99$ and unit extrapolation.
It tests $\|(\gamma x+A^*y,Ax-b)\|\le\eps$ at each iteration.
CGLS maintains $x=A^*z$ and $y=-\gamma z$ and checks the same
inequality once the computed feasibility residual is at most
$\eps$. It uses half a pair for the initial adjoint and one
pair per iteration and per explicit check.

\section{Image reconstruction and solver settings}\label{app:imaging}
The image tests in Section~\ref{sec:benchmarks} use the LFW subset in scikit-image
0.25.0. Calibration uses indices 0 to 9 and 100 to 109, counting
from zero. The remaining 90 faces and 90 background patches form
the test set. For a reference image $x^\natural$, set $A=A_a$
and $M=256$. The componentwise interval endpoints are
$l=M^{-1}\min\{M-1,\lfloor MAx^\natural\rfloor\}$ and $u=l+\bm1/M$.

Each of the six methods in Figure~\ref{fig:outer} has 36 candidate settings.
Calibration at $a=0.52$ allows $50\,000$ operator pairs per patch.
Settings are ranked first by the number of failures and then by
geometric mean cost, charging the full budget for a failure.
For Xu17, He26, and the ADMM variants, the geometric mean
of the final residuals breaks any remaining ties. For He26 and
H-ADMM, all 36 settings exhausted the budget on all 20 images,
so this last criterion determined the selection. The selected
settings apply at both blur levels. All runs use the CPU and
Python environment of Section~\ref{sec:experiments} with NumPy 2.1.3, SciPy 1.15.3,
and Numba 0.61.0.

\subsection{Common test and proximal steps}\label{app:image-test}
For $0\le x\le1$ and $y=(y^+,y^-)\ge0$, let $g=(Ax-u,l-Ax)$
and $v=\bm1+A^{\mathsf T}(y^+-y^-)$. The two minimum norm
components of the KKT operator in \eqref{KKT-op} are
\[
 r_i=\begin{cases}\min(v_i,0)&x_i=0,\\
                   \max(v_i,0)&x_i=1,\\ v_i&0<x_i<1,\end{cases}
 \qquad
 s_i=\begin{cases}-g_i&y_i>0,\\ -[g_i]_+&y_i=0.\end{cases}
\]
The common image test is
$\max\{\|r\|,\|s\|\}\le\eps_{\rm img}$.
It implies $\|(r,s)\|_{\cM^{-1}}\le\sqrt{\tau+\beta}\,\eps_{\rm img}$
in \eqref{output-accuracy}. RH checks the image test at every output and uses
$U_{\rm end}$ for restart. Its parameters are
$(\tau,\beta,\omega,\ell_{\rm init},\rho)=(2,8192,1.95,1,1/4)$,
$\theta=\rho/2$, $\chi=\rho/8$, and $e_0=0.3$. At each blur
level, the zero pair already meets the tolerance $\eps_{\rm img}=10^{-6}$ on
one image. RH counts one operator pair for its initial solve
on this image. The other five methods test the zero pair directly.

The image implementation of RH differs from the one analyzed
in Corollary~\ref{cor:restart-apg} in its inner starts and checks. A trial starts
at $\xi_s$ from Algorithm~\ref{alg:restart}. Each subsequent solve in that
trial starts at the latest primal output. A failed trial restores
$\xi_s$. Since $\|A\|\le1$, a Lipschitz bound is $L=\mu+2\beta$,
where $\mu=1/\tau$. If $y_i^++y_i^-\le\beta(u_i-l_i)$ at every
pixel, the upper and lower penalties cannot both be active
at any pixel, so $L=\mu+\beta$ suffices. APG checks \eqref{inner-accuracy} with
the minimum norm subgradient at initialization, after one step,
every eighth step, and at the end of each block of
$\lceil4\sqrt{L/\mu}\rceil$ steps. Each new block resets the
momentum.

The Restarted relaxed ALM (\texttt{Step}) removes the anchor term
and keeps all other RH settings. A second pair, RH4 and Step4, uses
$(\tau,\beta,\omega,\ell_{\rm init},\rho)=(1/2,512,1.9,4,1/2)$
with the same rules for $\theta,\chi,e_0$. Both parameter sets
satisfy $\theta+2\chi<\rho$, but neither satisfies the stronger
condition $2\theta+2\chi<\rho$ in Appendix~\ref{app:quadratic}.
At $\eps_{\rm img}=10^{-6}$, RH never increases the period on 159 images
at $a=0.52$ and 172 at $a=0.60$. On each of these images, RH
and \texttt{Step} have identical solve counts and operator costs.
Over all 180 images, RH uses $22.9\%$ and $10.8\%$ more operator
pairs in total than \texttt{Step}, respectively.
RH4 uses $17.4\%$ fewer pairs than Step4 at $a=0.52$ and
$4.7\%$ more at $a=0.60$.

\subsection{Competing methods}\label{app:competitors}
The implementations follow the methods cited in Section~\ref{sec:benchmarks}.
Xu17 introduces $Ax-z=0$, $l\le z\le u$,
with $z^0=l$ and signed multiplier $d^0=0$. At iteration $k\ge1$,
$\mu_k=0.1/k$, $P^k=\mu_k I$, and $\beta_k=\gamma_k=512k$.
For a given $x$, the minimizing slack is
\[
 z_k(x)=P_{[l,u]}\left(
 \frac{\beta_k Ax+d^{k-1}+\mu_k z^{k-1}}{\beta_k+\mu_k}\right).
\]
APG solves the reduced subproblem with Lipschitz bound
$\mu_k+\beta_k$ and tolerance $0.01k^{-2.25}$. Set $z^k=z_k(x^k)$
and $d^k=d^{k-1}+\beta_k(Ax^k-z^k)$. The projection gives the
normal $v^k=d^k-\mu_k(z^k-z^{k-1})\in N_{[l,u]}(z^k)$.
Both $x^k$ and its running average, with new weight $2/(k+1)$,
are tested with $([v^k]_+,[-v^k]_+)$. The extra adjoint product
costs half an operator pair. He26 treats the inequalities
directly with $(\alpha,\gamma,\tau,\sigma\tau,\beta)=(3,2,1/4,32,1)$,
APG tolerance $0.1k^{-2.25}$, and the projected multiplier.

The three ADMM variants use the same intermediate updates
\[
 \bar z=P_{[l,u]}(Ax+d/\sigma),\qquad
 \bar d=d+\sigma(Ax-\bar z),\qquad
 \bar x=P_{[0,1]}\left(x-\frac{\bm1+A^{\mathsf T}(2\bar d-d)}{\sigma}\right).
\]
The stopping test uses $\bar x$ and $([\bar d]_+,[-\bar d]_+)$.
Reusing products gives a cost of one operator pair per step.
For the methods of Sun et al., the parameters
$(\alpha,\sigma,\rho_A)$ are $(2,2,1.8)$ for H-ADMM and
$(4,4,2)$ for F-ADMM, where $\rho_A$ is the relaxation
parameter. RH-ADMM uses $(2,128,2)$ and resets the anchor
to $(\bar x,\bar d)$ and the counter to zero every 128 steps.
Its penalty and relaxation are tuned separately from those of
H-ADMM. At $\eps_{\rm img}=10^{-6}$, F-ADMM solves 172 of 180 problems
at $a=0.52$ and 179 at $a=0.60$, with median costs of $9658$
and $10\,582$ pairs, respectively. At each blur level, He26
and H-ADMM meet the tolerance only on the image solved at
initialization.

\section{How strong convexity affects the inner and outer steps}\label{app:strong}
Strong convexity of the objective can shorten the APG blocks.
If $f+p$ is $\mu$-strongly convex, then $\Phi(\cdot\,; w)$
is strongly convex with modulus at least $\mu_\Phi=\mu+1/\tau$.
In the proof of Lemma~\ref{lem:distance-apg}, replacing $1/\tau$ in the lower
bound on the objective gap by $\mu_\Phi$ shows that
$\lceil4\sqrt{\max\{L,\mu_\Phi\}/\mu_\Phi}\rceil$ steps suffice
to halve the distance to the minimizer.

Strong convexity alone does not imply a local error bound for
the outer iteration. Take $f(x)=x^2/2$,
$p(x)=|x|^{3/2}+\iota_{[-1,1]}(x)$, and $x\le0$, where
$\iota$ denotes the convex indicator. The unique KKT pair is
$(0,0)$. For $0<u<1$, let $w_u=(-u^2,u^2+3u/2)$.
The stationarity residual vanishes and $y>0$, so
$(0,u^2)\in\cA(w_u)$. Hence
$T(w_u+\cM^{-1}(0,u^2))=w_u$. By nonexpansiveness,
\[
 \cR_T(w_u)\le\sqrt\beta\,u^2,\qquad
 \dist_{\cM}(w_u,\Fix T)=\|w_u\|_{\cM}\ge\frac{3u}{2\sqrt\beta}.
\]
As $u\downarrow0$, the ratio of the residual to the distance
tends to zero. Theorem~\ref{thm:adaptive-total} still applies because its proof
requires no local error bound.

\FloatBarrier
\phantomsection
\addcontentsline{toc}{section}{References}
\begingroup
\small
\setlength{\emergencystretch}{3em}
\Urlmuskip=0mu plus 2mu

\endgroup
\end{document}